\documentclass[11pt,letterpaper]{article}

\usepackage[margin=1in]{geometry}
\usepackage[T1]{fontenc}
\usepackage[utf8]{inputenc}
\usepackage{lmodern}
\usepackage{microtype}
\usepackage{amsmath,amssymb,amsthm,mathtools}
\usepackage{booktabs}
\usepackage{xspace}
\usepackage{cite}
\usepackage[hidelinks]{hyperref}
\hypersetup{
  pdftitle={Finite-Maya coordinates and symmetry quotients for banded Toeplitz transfer matrices},
  pdfauthor={Max A. Alekseyev and Dmitry I. Khomovsky},
  pdfsubject={Boundary minors and exterior powers of companion matrices},
  pdfkeywords={banded Toeplitz matrices, transfer matrices, exterior powers, Maya diagrams, Jacobi-Trudi determinants}
}

\newtheorem{theorem}{Theorem}[section]
\newtheorem{proposition}[theorem]{Proposition}
\newtheorem{lemma}[theorem]{Lemma}
\newtheorem{corollary}[theorem]{Corollary}

\theoremstyle{remark}
\newtheorem{remark}[theorem]{Remark}

\newcommand{\defeq}{:=}
\newcommand{\coef}[1]{\mathop{[\![#1]\!]}\xspace}

\title{Finite-Maya coordinates and symmetry quotients\\
for banded Toeplitz transfer matrices}
\author{Max A. Alekseyev\thanks{The George Washington University, Washington, DC, USA.
Email: \href{mailto:maxal@gwu.edu}{maxal@gwu.edu}.}
\and Dmitry I. Khomovsky\thanks{Independent Researcher.
Email: \href{mailto:dmkhomovsky@gmail.com}{dmkhomovsky@gmail.com}.}}
\date{}

\begin{document}
\maketitle

\begin{abstract}
A banded Toeplitz determinant can be computed by propagating boundary
minors or by iterating a scaled exterior power of a companion matrix.
We construct an explicit change of coordinates between the two full
transfer spaces. For lower and upper bandwidths $m$ and $p$, finite Maya
diagrams index a matrix $K$ of bordered Jacobi--Trudi determinants.
For outer diagonal entries $a_{-m}$ and $a_p$, we prove
$\det K=\pm(a_p/a_{-m})^E$ with $E:=m\binom{m+p-2}{p-1}$.
The resulting similarity holds whenever $a_{-m}a_p\ne0$, even at
repeated roots of the symbol. We give boundary
vectors for fixed corners that remain valid when the leading block is
singular. For position-dependent diagonals we construct moving similarities
for $p\le 3$ and identify the monodromy for periodic coefficients.
For balanced symmetric bands the principal determinant has a primitive
realization of Catalan dimension in characteristic zero. We also obtain
a subquotient in odd characteristic. For balanced skew-symmetric bands of
arbitrary width we construct a sparse Hodge involution directly on
boundary minors. One transfer step exchanges its two eigenspaces.
\end{abstract}



\section{Introduction}

Let $m,p\ge1$ and consider the Laurent polynomial and its Toeplitz sections
\[
 a(z):=\sum_{s=-m}^{p}a_sz^s,\qquad
 A_n:=(a_{j-i})_{i,j=1}^n,\qquad q(z):=z^m a(z),
\]
where $a_s:=0$ outside $[-m,p]$. We call the band \emph{genuine} if
$a_{-m}a_p\ne0$. We assume this throughout unless stated otherwise.
There are two ways to propagate $\det A_n$ as $n$
increases. A row-column Laplace expansion updates a sparse system of
boundary minors. A companion matrix for $q$ acts on a fixed exterior
power. Both systems have dimension $\binom{m+p}{p}$, but a single scalar
sequence need not determine the action on either space. In particular,
symmetry can lower the order of the scalar recurrence. How can one pass
explicitly between the two full state vectors, even at such specializations?

\paragraph{The coordinate map.}
We use the two determinant transfers of
\cite{AlekseyevKhomovskyToeplitz2026}, recalled in
Section~\ref{sec:two-models}. Write $[d]:=\{1,\ldots,d\}$ and
$\binom{[d]}j$ for its $j$-element subsets. The row-column transfer $Q$
has one state for each pair
$A\in\binom{[m]}j$, $B\in\binom{[p]}j$ at exchange level $j$.
The increasing-rows construction acts on complementary cofactors by
$T:=(-1)^pa_p\bigwedge^p C_q$, where $C_q$ is the Frobenius companion
of $q/a_p$. A finite Maya diagram records the occupied and vacant
positions in a finite interval. Here it identifies each pair $(A,B)$
with a partition in the $p\times m$ rectangle whose Durfee square has
side $j$ (Section~\ref{sec:partitions}).

Generic similarity of $Q$ and $T$ follows from the scalar recurrence
\cite[Theorem~4.4]{AlekseyevKhomovskyToeplitz2026}. To obtain a map
that also works when the scalar order drops, we expand every normalized
boundary minor in compound coordinates.
The coefficients form a matrix $K$ of bordered Jacobi--Trudi determinants
(Theorem~\ref{thm:maya-expansion}). Its columns involve both positive
and negative shifts of the companion. Ordering their Pl\"ucker coordinates
by exchange level and then by Gale order gives a block triangular matrix.
After rescaling the columns, the diagonal blocks are exterior powers of
matrices of determinant one. Theorem~\ref{thm:detK} gives
\[
 \det K=\pm e_{m+p}^{-m\binom{m+p-2}{p-1}},\qquad
 e_{m+p}:=(-1)^{m+p}\frac{a_{-m}}{a_p}.
\]
A diagonal sign matrix $D$ and the $p$th compound $H^{(p)}$ of a Hankel
symmetrizer then give the direct similarity
\[
 A:=H^{(p)}K^{-\mathsf T}D,\qquad AQ=TA
 \qquad\text{(Theorem~\ref{thm:explicit-similarity}).}
\]
The determinant formula shows why the map survives every collision of
roots on the genuine-band locus. No choice of eigenvectors is needed.

\paragraph{Relation to earlier work.}
If $\xi_1,\ldots,\xi_{m+p}$ are the roots of $q$, the characteristic values
in Widom's formula \cite{Widom1958} are
\[
 (-1)^pa_p\prod_{i\in I}\xi_i,\qquad I\in\binom{[m+p]}p.
\]
They give an annihilating polynomial of degree $\binom{m+p}{p}$, with
multiplicities retained under specialization. Shevelev's associated-matrix
construction gives a compound interpretation of the product spectrum
\cite{Shevelev1991,Shevelev1992,Shevelev1993}. For background on banded
Toeplitz matrices see B\"ottcher and Grudsky \cite{BottcherGrudsky2005}.
Alexandersson \cite{Alexandersson2012} treats the recurrences and related
minors in terms of Schur polynomials.

Bump and Diaconis \cite{BumpDiaconis2002} used symmetric functions
to study Toeplitz minors. Maximenko and Moctezuma-Salazar
\cite{MaximenkoMoctezuma2017} give skew Schur formulas for banded cofactors
and eigenvectors. See also \cite{GarciaGarciaTierz2020,Petrov2026} and,
for Maya diagrams in determinant expansions,
\cite{DelMonteDesirajuGavrylenko2023}. Tierz
\cite[Proposition~3.8]{Tierz2026} specializes the identities of
Garc{\'i}a-Garc{\'i}a and Tierz \cite{GarciaGarciaTierz2020} to evaluate
the principal determinant for a product of symmetric tridiagonal symbols
as a rectangular Schur polynomial in reciprocal root pairs, including
coincident roots. Its partition $(n^m)$ grows with the matrix order $n$.
Our rectangle stays fixed as $n$ varies because its partitions index the
entire transfer basis.

\paragraph{Boundaries and moving diagonals.}
Section~\ref{sec:similarity} applies the coordinate map to ordinary
fixed-corner matrices arising from vaporisation
\cite{AlekseyevKhomovskyVaporisation2026}. Signed bordered minors give
the determinant-weighted initial Pl\"ucker vector even for a singular
leading block. We also treat independent $2\times2$ corners at both ends
of a band of semibandwidth four.

For position-dependent diagonals, the sparse transfer becomes a sequence
$Q[k]$. Section~\ref{sec:nonautonomous} gives moving changes of coordinates
for $p\le3$, including an explicit determinant for every $(m,3)$ band.
For periodic coefficients the intermediate changes cancel over a period.
The resulting similarity of monodromy matrices yields a constant-coefficient
annihilator on each residue class. In the reflection-compatible $(3,3)$
case we first identify the raw Dodgson companion by a local diagonal gauge
of the reversed dual of the moving companion. We then apply the triangular
standardization of \cite{AlekseyevKhomovskyDodgson2026}. Keeping the two
steps separate gives the scalar normalizations and the principal readout
for the $20\to14$ primitive and exchanged $20\to10$ Hodge maps.

\paragraph{Symmetry and observability.}
Section~\ref{sec:symquotients} constructs a reduced polynomial from the
coefficients of a reciprocal or anti-reciprocal polynomial. On the
full-rank locus the corresponding companion is an observable quotient
of the middle compound. The variable $x+x^{-1}$ also
occurs in the symplectic alphabets of \cite{AlexanderssonEtAl2021}.
The Dodgson structural paper \cite{AlekseyevKhomovskyDodgson2026}
supplies the fundamental recurrence for two independent condensation
layers and proves generic scalar sharpness. We apply the quotient to that
recurrence. Our explicit boundary-minor maps concern ordinary matrices.

For balanced symmetric bands, the principal determinant has a primitive
symplectic realization of Catalan dimension
(Corollary~\ref{cor:catalan-primitive}). Its grading is distinct from the
exchange levels in \eqref{eq:sigmaAB}. At $m=3$ and $j=2$, seven minors
in our convention are linearly independent over the constants. Changing
one signature gives a different list with a six-dimensional level-two
sequence span
\cite[Propositions~2.1--2.2]{AlekseyevKhomovskySymmetriesSupplement2026}.
Section~\ref{subsec:structural-intermediate} explains the distinction.
In odd characteristic, we transport the integral Weyl span and the radical
of its specialized pairing from \cite{AlekseyevKhomovskyDodgson2026}.
The resulting subquotient carries the principal orbit and its observable
and has a basis indexed by bounded-height two-colored Motzkin paths.

For balanced skew-symmetric bands, the Hodge involution has a sparse
formula in the row-column coordinates themselves. Away from the exceptional
case $1\in A\cap B$, it transposes the subset pair. A bordered Jacobi--Trudi
identity supplies the missing terms in that case.
Theorem~\ref{thm:explicit-skew-hodge} gives
\[
 J^2=I,\qquad JQ=-QJ.
\]
Thus $Q$ exchanges the two eigenspaces and $Q^2$ preserves each.
An augmented-minor argument gives a moving version in every balanced
semibandwidth (Theorem~\ref{thm:flagged-moving-skew-hodge}), even though
the full moving similarity remains open for $p\ge4$.

\section{Two determinant transfer models}\label{sec:two-models}

We recall the two transfers of \cite{AlekseyevKhomovskyToeplitz2026}
and specify the ordering and signs of their coordinates. All submatrix
indices are taken in increasing order. We use a minor only when its
indices are valid. The range $n\ge\max(m,p)$ suffices for all states
below.

\subsection{The compound companion state}

Put
\[
 d_0:=m+p,
\]
and let $C_q$ be the Frobenius companion matrix of the monic polynomial
$q(z)/a_p$, in the convention
\[
 C_q\mathbf e_i=\mathbf e_{i+1}\qquad(1\le i<d_0),
\]
where $\mathbf e_1,\ldots,\mathbf e_{d_0}$ is the standard basis.
For a $p$-subset $I\subseteq[d_0]$, define
\begin{equation}\label{eq:DeltaI}
 \Delta_I(n)\defeq
 \det A_{n+p}\!\left[
   \{1,\ldots,n\},
   \{1,\ldots,n+p\}\setminus
   \{n-m+i:i\in I\}
 \right].
\end{equation}
Let
\[
 B_0:=\{m+1,\ldots,d_0\},
\qquad
 Y_I(n)\defeq
 (-1)^{\sum_{i\in I}i-\sum_{i\in B_0}i}\Delta_I(n).
\]
Then $\Delta_{B_0}(n)=\det A_n$.

The associated-matrix construction of Shevelev \cite{Shevelev1991}
explains the exterior power in the next proposition. The identification
of its coordinates with these specific cofactors is
\cite[Theorem~3.3]{AlekseyevKhomovskyToeplitz2026}, with $m_1=m$ and $m_2=p$.

\begin{proposition}\label{prop:compound-transfer}
With coordinates indexed by the $p$-subsets of $[d_0]$,
\begin{equation}\label{eq:compound-transfer}
 Y(n+1)=T\,Y(n),
 \qquad
 T=(-1)^pa_p\,\bigwedge^p C_q.
\end{equation}
Moreover, these coordinates are, up to the standard cofactor signs and a
uniform shift of $n$, the complementary cofactors occurring in the
increasing-rows construction of the companion paper.
\end{proposition}

\subsection{Normalized row-column states}

The row-column Laplace algorithm works with normalized signatures of
boundary minors.  At level $j$, let $\ell=j+1$ and write a final normalized
representative as
\[
 R=(\ell,R_2,\ldots,R_\ell),
 \qquad
 C=(\ell,C_2,\ldots,C_\ell).
\]
If $x_1<\cdots<x_j$ and $y_1<\cdots<y_j$ are the increasing rearrangements
of the tails $R_2,\ldots,R_\ell$ and $C_2,\ldots,C_\ell$, respectively, the
state $\sigma:=(R,C)$ has the following concrete interpretation. Put
\[
 R_n:=[n+j]\setminus\{n+x_t:1\le t\le j\},\qquad
 C_n:=[n+j]\setminus\{n+y_t:1\le t\le j\}.
\]
The normalized boundary minor is $M_\sigma(n):=\det A_{n+j}[R_n,C_n]$.
The two leading entries $\ell$ mark the moving boundary and delete no
additional row or column.

For $A\in\binom{[m]}j$ and $B\in\binom{[p]}j$, define
\[
 \widehat A:=
 \begin{cases}
 (A\setminus\{1\})\cup\{m+1\},&1\in A\cap B,\\
 A,&\text{otherwise}.
 \end{cases}
\]
Writing $B=\{b_1<\cdots<b_j\}$ and
$\widehat A=\{\widehat a_1<\cdots<\widehat a_j\}$, put
\begin{equation}\label{eq:sigmaAB}
 \Sigma(A,B):=
 \left(
  (\ell,\ell-b_1,\ldots,\ell-b_j),
  (\ell,\ell-\widehat a_1,\ldots,\ell-\widehat a_j)
 \right).
\end{equation}
For $j=0$ this is the principal state, with $M_\sigma(n)=\det A_n$.
The dependence of $\widehat A$ on $B$ is essential. For example, if
$m=p=3$, $A=\{1,3\}$, and $B=\{1,2\}$, then $\widehat A=\{3,4\}$.
The minor deletes rows $n+1,n+2$ and columns $n-1,n$ from $A_{n+2}$.

By \cite[Theorem~4.1]{AlekseyevKhomovskyToeplitz2026}, the symbolic
row-column algorithm reaches precisely the states \eqref{eq:sigmaAB} with
\[
 0\le j\le\min(m,p),\qquad
 A\in\binom{[m]}j,\qquad B\in\binom{[p]}j.
\]
Consequently the number of level-$j$ states and the total number of states
are
\begin{equation}\label{eq:statecount}
 N_j=\binom mj\binom pj,
 \qquad
 \sum_jN_j=\binom{m+p}{p}.
\end{equation}
Let $Q$ denote the determinant row-column transfer matrix in this state
basis, so that the column vector $M(n)=(M_\sigma(n))_\sigma$ satisfies
\begin{equation}\label{eq:Qtransfer}
 M(n+1)=Q M(n).
\end{equation}

For an integer $r$ and a positive integer $d$, write
$\langle r\rangle_d$ for the representative of $r$ modulo $d$ in $[d]$.

\section{Finite-Maya coordinates}\label{sec:maya}

Normalize the elementary symmetric functions of the roots of $q$ by
\begin{equation}\label{eq:normalized-e}
 e_r:=(-1)^r\frac{a_{p-r}}{a_p}\qquad(0\le r\le d_0),
\end{equation}
so $e_0=1$. Set $e_r:=0$ for $r<0$ or $r>d_0$. Define the complete
homogeneous functions by coefficient extraction,
\begin{equation}\label{eq:hgf}
 E_q(t):=\sum_{s=0}^{d_0}(-1)^se_st^s,\qquad
 h_r:=\coef{t^r}E_q(t)^{-1}\quad(r\ge0),\qquad h_r:=0\quad(r<0).
\end{equation}
Thus $\sum_{r\ge0}h_rt^r=E_q(t)^{-1}$. Both the $h_r$ and the companion
relation below are defined over
\[
 \mathcal R\defeq
 \mathbb Z[e_1,\ldots,e_{d_0-1},e_{d_0}^{\pm1}].
\]

Define companion vectors $c(r)\in\mathcal R^{d_0}$ by
\[
 c(r)=\mathbf e_r\qquad(1\le r\le d_0),
\]
and extend them in both directions by
\begin{equation}\label{eq:companion-vector-rec}
 c(r+d_0)=e_1c(r+d_0-1)-e_2c(r+d_0-2)+\cdots
             +(-1)^{d_0+1}e_{d_0}c(r).
\end{equation}
Since $e_{d_0}$ is invertible in $\mathcal R$, this recurrence is reversible.

Let $\sigma$ be a final normalized state of level $j$, length
$\ell=j+1$, with increasing tails $x_1<\cdots<x_j$ and
$y_1<\cdots<y_j$.  Put
\[
 \gamma_\sigma=(y_1,\ldots,y_j,j+1,j+2,\ldots,j+p).
\]
Let $C_\sigma$ be the $d_0\times(p+j)$ matrix
\[
 C_\sigma=[c(\gamma_1)\ \cdots\ c(\gamma_{p+j})]
\]
and let $B_\sigma$ be the $j\times(p+j)$ matrix
\begin{equation}\label{eq:Bsigma}
 (B_\sigma)_{t,b}=h_{\gamma_b-p-x_t}.
\end{equation}
For a $p$-subset $I\subseteq[d_0]$, define
\begin{equation}\label{eq:KIsigma}
 K_{I,\sigma}\defeq
 \det\begin{bmatrix}C_\sigma[I,:]\\B_\sigma\end{bmatrix}.
\end{equation}
This is a finite determinant; indices outside $[d_0]$ are handled only
through the reversible companion recurrence \eqref{eq:companion-vector-rec}.

For $I=\{i_1<\cdots<i_p\}\subseteq[d_0]$, define the standard compound
coordinate
\begin{equation}\label{eq:UI}
 U_I(n)\defeq\det\bigl[h_{n+i_b-a}\bigr]_{a,b=1}^p.
\end{equation}

We first isolate the Jacobi--Trudi form that makes the coordinate change
transparent.  General Toeplitz-minor/skew-Schur formulas are classical; see
\cite{Alexandersson2012,MaximenkoMoctezuma2017,GarciaGarciaTierz2020}.
The following is the direct specialization to our boundary signature and
normalization.

\begin{lemma}\label{lem:bordered-JT}
For a state $\sigma$ as above,
\begin{equation}\label{eq:bordered-JT}
 (-1)^{np+\sum_t x_t+\sum_t y_t}a_p^{-n}M_\sigma(n)
 =
 \det\begin{bmatrix}
  \bigl(h_{n+\gamma_b-a}\bigr)_{\substack{1\le a\le p\\1\le b\le p+j}}\\[2mm]
  B_\sigma
 \end{bmatrix}.
\end{equation}
\end{lemma}

\begin{proof}
Set $L:=n+j+p$ and form the unit upper-triangular matrix
$V:=((-1)^{b-a}e_{b-a})_{a,b=1}^L$. By \eqref{eq:hgf},
$(V^{-1})_{ab}=h_{b-a}$. For $r\in R_n$ and $c\in C_n$ we have
$a_{c-r}=a_p V_{c,p+r}$. Thus the transpose of the retained submatrix
is $a_p V[C_n,p+R_n]$, where $p+R_n:=\{p+r:r\in R_n\}$. Jacobi's
complementary-minor identity and $\det V=1$ give
\[
 a_p^{-n} M_\sigma(n)
 =(-1)^{np+\sum_{r\in R_n}r+\sum_{c\in C_n}c}
 \det V^{-1}[(p+R_n)^c,C_n^c].
\]
The complements in $[L]$, in increasing order, are
\[
 (p+R_n)^c=[p]\cup\{n+p+x_t:1\le t\le j\},\qquad
 C_n^c=\{n+\gamma_b:1\le b\le p+j\}.
\]
The first $p$ inverse rows therefore give $h_{n+\gamma_b-a}$ and the
remaining $j$ rows give $h_{\gamma_b-p-x_t}$. Finally, the sum of the
retained row and column indices has the same parity as the sum of the
deleted indices, $2nj+\sum_t(x_t+y_t)$. This proves \eqref{eq:bordered-JT}.
\end{proof}

\begin{theorem}\label{thm:maya-expansion}
For every row-column state $\sigma$ and every $n\ge1$ for which the
corresponding boundary minor is defined,
\begin{equation}\label{eq:maya-expansion}
 (-1)^{np+\sum_t x_t+\sum_t y_t}a_p^{-n}M_\sigma(n)
 =\sum_{I\in\binom{[d_0]}p}K_{I,\sigma}U_I(n).
\end{equation}
\end{theorem}

\begin{proof}
Set
\[
 R(n)=\bigl(h_{n+i-a}\bigr)_{\substack{1\le a\le p\\1\le i\le d_0}}.
\]
Then by definition
\begin{equation}\label{eq:UI-minor}
 \det R(n)[:,I]=U_I(n).
\end{equation}
For an integer $r$, let
\[
 v_n(r)=\bigl(h_{n+r-a}\bigr)_{a=1}^p.
\]
The generating relation \eqref{eq:hgf} gives the order-$d_0$ recurrence
\eqref{eq:companion-vector-rec} for $h_s$ whenever the leading index
$s$ is at least $1$.  We only need this recurrence on the finite set of
indices occurring in $\gamma_\sigma$.  Its smallest possible value is
$r=j-m$ (the exceptional seam case $\widehat a=m+1$).  For such an $r$ and
for $1\le a\le p$, the leading complete-homogeneous index in one recurrence
step is
\[
 n+r+d_0-a\ge n+j\ge1.
\]
Thus no backward propagation used here crosses the exceptional identity at
$h_0=1$.  Since
$v_n(r)=R(n)\mathbf e_r$ for $1\le r\le d_0$, reversibility of the companion
recurrence therefore gives
\begin{equation}\label{eq:vRc}
 v_n(r)=R(n)c(r)
\end{equation}
for every $r$ that occurs in $\gamma_\sigma$.

Hence the upper $p$ rows in \eqref{eq:bordered-JT} form the matrix
$R(n)C_\sigma$, and
\begin{equation}\label{eq:block-factorization}
 \begin{bmatrix}R(n)C_\sigma\\ B_\sigma\end{bmatrix}
 =
 \begin{bmatrix}R(n)&0\\0&I_j\end{bmatrix}
 \begin{bmatrix}C_\sigma\\B_\sigma\end{bmatrix}.
\end{equation}
Apply Cauchy--Binet.  A nonzero maximal minor of the left factor must use all
$j$ columns belonging to the $I_j$ block and exactly $p$ columns
$I\subseteq[d_0]$ belonging to $R(n)$.  The corresponding two factors are,
by \eqref{eq:UI-minor} and \eqref{eq:KIsigma}, respectively $U_I(n)$ and
$K_{I,\sigma}$.  Summing over all $p$-subsets $I$ and invoking
Lemma~\ref{lem:bordered-JT} gives \eqref{eq:maya-expansion}.
\end{proof}

Let
\[
 K=(K_{I,\sigma}),
\]
with rows indexed by the $p$-subsets of $[d_0]$ and columns by the normalized
row-column states \eqref{eq:sigmaAB}.  By \eqref{eq:statecount}, $K$ is a
square matrix of order $\binom{d_0}{p}$.

\section{Invertibility of the coordinate matrix}\label{sec:invertibility}

Put
\begin{equation}\label{eq:Eexponent}
 E=m\binom{d_0-2}{p-1}.
\end{equation}

The reversible companion recurrence makes the entries of $K$ Laurent
polynomials in $e_{d_0}$.  We first record a denominator bound that is valid
before any specialization.

\begin{lemma}\label{lem:controlled-pole}
For a state $\sigma$ of level $j$, put
\[
 q_*(\sigma)=
 \begin{cases}
 0,&j=0,\\
 \max(0,1-y_1),&j>0.
 \end{cases}
\]
Then for every $I\in\binom{[d_0]}p$,
\begin{equation}\label{eq:correct-denominator-control}
 e_{d_0}^{q_*(\sigma)}K_{I,\sigma}
 \in\mathbb Z[e_1,\ldots,e_{d_0}].
\end{equation}
\end{lemma}

\begin{proof}
Expand \eqref{eq:KIsigma} along its bottom $j$ rows.  Each term is a
polynomial minor of $B_\sigma$ times a $p\times p$ minor of $C_\sigma$.
Put $r=q_*(\sigma)$.  With our companion convention, $c(s)=C_q^{s-1}\mathbf e_1$ for every integer $s$, so the companion vectors satisfy
\[
 c(s)=C_q^{-r}c(s+r).
\]
By the definition of $r$, all shifted indices $s+r$ that occur in
$C_\sigma$ are positive.  Hence the matrix formed from the shifted columns
$c(s+r)$ is polynomial in $e_1,\ldots,e_{d_0}$; indices above $d_0$ use only
forward recurrence.

Cauchy--Binet expresses every relevant $p$-minor after the common factor
$C_q^{-r}$ as a sum of $p$-minors of $C_q^{-r}$ times polynomial minors.
Apply Jacobi's complementary-minor identity to
$C_q^{-r}=(C_q^r)^{-1}$.  Since $\det C_q=e_{d_0}$, every $p$-minor of this inverse has denominator
$\det(C_q^r)=e_{d_0}^r$, with polynomial numerator.  Multiplying the Laplace
expansion by $e_{d_0}^r$ proves \eqref{eq:correct-denominator-control}.
\end{proof}

The entries are also weighted homogeneous.  Give $e_r$ degree $r$ and
$e_{d_0}^{-1}$ degree $-d_0$.  Then
\begin{equation}\label{eq:weighted-degrees}
 \deg c_i(r)=r-i,
 \qquad
 \deg h_r=r,
\end{equation}
and for $I\in\binom{[d_0]}p$,
\begin{equation}\label{eq:degree-Kentry}
 \deg K_{I,\sigma}
 =\sum_{b=1}^{p+j}\gamma_b
   -\sum_{i\in I}i
   -jp-\sum_{t=1}^j x_t.
\end{equation}
In particular, $\det K$ is weighted homogeneous whenever it is nonzero.

\begin{theorem}
\label{thm:terminal-invertibility}
Under the specialization
\begin{equation}\label{eq:terminal-specialization}
 e_1=\cdots=e_{d_0-1}=0,
\end{equation}
the matrix $K$ is a weighted permutation matrix.  More precisely, if
$\sigma=\Sigma(A,B)$ and
\[
 q(\sigma)=\#\{t:y_t\le0\},
\]
then its unique nonzero entry lies in the row
\begin{equation}\label{eq:IAB}
 I(A,B)=\{\langle g\rangle_{d_0}:g\in G(A,B)\},
\end{equation}
where
\begin{equation}\label{eq:GAB}
 G(A,B)=
 \{\ell-\widehat a:\widehat a\in\widehat A\}
 \cup
 \{p+\ell-b:b\in[p]\setminus B\},
\end{equation}
and that entry equals $\pm e_{d_0}^{-q(\sigma)}$.  The map
$(A,B)\mapsto I(A,B)$ is a bijection.  Consequently
\begin{equation}\label{eq:terminal-detK}
 \left.\det K\right|_{e_1=\cdots=e_{d_0-1}=0}
 =\pm e_{d_0}^{-E}.
\end{equation}
In particular, $\det K$ is not the zero rational function, and $K$ is
invertible on a nonempty Zariski-open subset of the genuine-band parameter
space.
\end{theorem}

\begin{proof}
Under \eqref{eq:terminal-specialization},
\begin{equation}\label{eq:specialized-companion}
 c(r+d_0)=(-1)^{d_0+1}e_{d_0}c(r),
\end{equation}
and \eqref{eq:hgf} shows that $h_r$ vanishes unless $d_0\mid r$.
Thus each companion column is supported on one residue class modulo $d_0$,
and each fixed Jacobi--Trudi row can meet only its matching residue class.
The residue constraints give exactly \eqref{eq:GAB}--\eqref{eq:IAB}, and the
wraps of the nonpositive $y_t$ contribute
$\pm e_{d_0}^{-q(\sigma)}$.

It remains to check that the rows \eqref{eq:IAB} are all distinct.  Let
$I\in\binom{[d_0]}p$ and, for $0\le r\le\min(m,p)$, let $W_r$ be the cyclic
interval of the $m$ residues represented by
\[
 r-m+1,r-m+2,\ldots,r,
\]
and put
\[
 F_r=|I\cap W_r|-r.
\]
Then $F_0\ge0$, while $F_{\min(m,p)}\le0$, and
\[
 F_r-F_{r-1}
 =\mathbf 1_I(r)-\mathbf 1_I(p+r)-1\le0
\]
(with residues read modulo $d_0$).  Hence there is a unique smallest $j$
with $F_j\le0$.

Choose for each residue of $I$ its unique representative in the interval
$(j-m,p+j]$, and split these representatives into
$X=\{g:g\le j\}$ and $Y=\{g:g>j\}$.  If $F_j=0$, then
$|X|=j$, $|Y|=p-j$, and
\[
 \widehat A=\{j+1-x:x\in X\},
 \qquad
 B=[p]\setminus\{p+j+1-y:y\in Y\}
\]
recovers the unique pair $(A,B)$.  Minimality of $j$ excludes the only
inconsistent possibility $1\in B$ and $1\in\widehat A$.  If $F_j=-1$,
then necessarily $p+j\in I$ and $j\notin I$.  Replace the representative
$p+j$ by the congruent representative $j-m$ before making the same split.
This produces $m+1\in\widehat A$ and $1\in B$; replacing $m+1$ by $1$
recovers $A$.  Thus \eqref{eq:IAB} is a bijection.

Finally,
\[
 q(\Sigma(A,B))
 =\#\{\widehat a\in\widehat A:\widehat a\ge j+1\}.
\]
At level $j\ge1$, separating the states according as $1\notin B$ or
$1\in B$ gives
\begin{equation}\label{eq:Qj}
 Q_j=
 \binom{m-1}{j-1}
 \left[
  (m-j)\binom{p-1}{j}
  +(m-j+1)\binom{p-1}{j-1}
 \right].
\end{equation}
Here $Q_j$ denotes the sum of $q(\sigma)$ over level $j$. Indeed, for
each fixed $B$, every eligible value of $a$ occurs in
$\binom{m-1}{j-1}$ choices of $A$. There are $m-j$ such values, with
one additional value $a=1$ when $1\in B$. The level-zero contribution
is $0$. For $m>1$, Pascal's identity rewrites \eqref{eq:Qj} as
\[
 Q_j=(m-1)\binom{m-2}{j-1}\binom pj+
        \binom{m-1}{j-1}\binom{p-1}{j-1}.
\]
Summing each term by Vandermonde's identity gives the following formula,
which also follows directly from \eqref{eq:Qj} for $m=1$.
\begin{equation}\label{eq:qsum}
 \sum_\sigma q(\sigma)
 =m\binom{m+p-2}{p-1}=E.
\end{equation}
Taking the product of the unique specialized entries gives
\eqref{eq:terminal-detK}.
\end{proof}

The next lemma removes the bordered part of \eqref{eq:KIsigma} and exposes
the exterior-algebra filtration used in the determinant proof.

\begin{lemma}\label{lem:plucker-column}
Let $\sigma=\Sigma(A,B)$ have level $j$.  Put
\[
 Q_B\defeq\{p+1-b:b\in B\},
 \qquad
 J_B\defeq[p]\setminus Q_B,
\]
and, for $q\in[p]$, define
\begin{equation}\label{eq:ujq}
 u_{j,q}\defeq\sum_{r=1}^{q}(-1)^{q-r}e_{q-r}\mathbf e_{j+r}.
\end{equation}
There is a sign $\varepsilon_\sigma\in\{\pm1\}$, depending only on the
chosen row and column orders, such that the column
$(K_{I,\sigma})_I$ is the vector of Pl\"ucker coordinates of
\begin{equation}\label{eq:plucker-column}
 \varepsilon_\sigma\,
 c(y_1)\wedge\cdots\wedge c(y_j)
 \wedge\bigwedge_{q\in J_B}u_{j,q}.
\end{equation}
The factors indexed by $J_B$ are taken in increasing order.
The $p-j$ tail vectors in \eqref{eq:plucker-column} lie in
\[
 E_j\defeq\operatorname{span}_{\mathcal R}
 \{\mathbf e_{j+1},\ldots,\mathbf e_{j+p}\}.
\]
\end{lemma}

\begin{proof}
Let
\[
 \mathsf H_p\defeq(h_{q-r})_{1\le r,q\le p}.
\]
By \eqref{eq:hgf},
\[
 \mathsf H_p^{-1}
 =\bigl((-1)^{q-r}e_{q-r}\bigr)_{1\le r,q\le p}.
\]
In \eqref{eq:KIsigma}, multiply the last $p$
columns by $\mathsf H_p^{-1}$, leaving the first $j$ columns fixed.  This
has determinant one.  The bottom entries under the first $j$ columns vanish:
for $b\in B$ and $\widehat a\in\widehat A$,
\[
 (j+1-\widehat a)-p-(j+1-b)=b-\widehat a-p\le-1.
\]
The bottom-right block before the column operation is, up to its row order,
the submatrix $\mathsf H_p[Q_B,:]$; afterward it is the corresponding row
submatrix of the identity.  Expansion along these $j$ bottom rows therefore
retains exactly the tail columns indexed by $J_B$.  Their upper parts are
\eqref{eq:ujq}, while the first $j$ upper columns remain
$c(y_1),\ldots,c(y_j)$.  The expansion and ordering signs combine into
$\varepsilon_\sigma$.
\end{proof}

For two $j$-subsets
$B'=(b'_1<\cdots<b'_j)$ and $B=(b_1<\cdots<b_j)$ of $[p]$, write
\[
 B'\preceq B
 \quad\Longleftrightarrow\quad
 b'_r\le b_r\ \text{ for all }r.
\]
This is the Gale order.

\begin{theorem}\label{thm:shell-gale}\label{lem:shell-gale}
Reindex the rows of $K$ by row-column states through the terminal bijection
$\tau\mapsto I(\tau)$ of Theorem~\ref{thm:terminal-invertibility}.  Let
$\tau=\Sigma(A',B')$ and $\sigma=\Sigma(A,B)$, and write
$\operatorname{lev}(\Sigma(A,B))\defeq|A|$.
Then
\begin{enumerate}
\item if $\operatorname{lev}(\tau)>\operatorname{lev}(\sigma)$, then
      $K_{I(\tau),\sigma}=0$;
\item if both states have level $j$ and $K_{I(\tau),\sigma}\ne0$, then
      $B'\preceq B$.
\end{enumerate}
Consequently, ordering first by level and then, within each level, by any
linear extension of Gale order on $B$ makes $K$ block upper triangular.
\end{theorem}

\begin{proof}
Suppose $\sigma$ has level $j$.  By Lemma~\ref{lem:plucker-column}, a
nonzero $p$-coordinate must use at least $p-j$ of the coordinate directions
in $E_j$.  Thus
\begin{equation}\label{eq:shell-support}
 K_{I,\sigma}\ne0
 \quad\Longrightarrow\quad
 |I\cap[j+1,j+p]|\ge p-j.
\end{equation}
There are exactly
\[
 \sum_{t=0}^{j}\binom mt\binom pt
\]
$p$-subsets satisfying \eqref{eq:shell-support}: $t$ is the number of
chosen coordinates outside $[j+1,j+p]$.  On the other hand, this is exactly the
number of row-column states of levels at most $j$.  The terminal row of a
level-$h$ state, $h\le j$, has at least $p-h$ tail pivots in
$[h+1,h+p]$; moving the interval to $[j+1,j+p]$ can lose at most $j-h$ of
them.  Hence every such terminal row satisfies \eqref{eq:shell-support}.
The terminal bijection therefore identifies the rows satisfying
\eqref{eq:shell-support} precisely with the states of level at most $j$,
proving the first assertion.

Now let both states have level $j$.  In the basis
$\mathbf e_{j+1},\ldots,\mathbf e_{j+p}$, the tail vectors
$u_{j,q}$ form the columns of the unit upper-triangular matrix
\begin{equation}\label{eq:tail-U}
 \mathsf U\defeq(\mathsf U_{r,q})_{1\le r,q\le p},
 \qquad
 \mathsf U_{r,q}\defeq
 \begin{cases}
 (-1)^{q-r}e_{q-r},&r\le q,\\
 0,&r>q.
 \end{cases}
\end{equation}
If $R=(r_1<\cdots<r_{p-j})$ and
$J=(q_1<\cdots<q_{p-j})$, then
\begin{equation}\label{eq:upper-minor-support}
 \det\mathsf U[R,J]\ne0
 \quad\Longrightarrow\quad
 r_s\le q_s\quad(1\le s\le p-j).
\end{equation}
Indeed, if $r_s>q_s$, the first $s$ selected columns have support in at
most the first $s-1$ selected rows, and their determinant vanishes.

The terminal row $I(A',B')$ meets $[j+1,j+p]$ in $j+J_{B'}$, except
that if $1\in A'\cap B'$ it has one additional point $j+p$.
To see this directly from \eqref{eq:GAB}, positive companion pivots lie
at or below $j$, and ordinary nonpositive companion pivots wrap strictly
above $j+p$.  Only the exceptional defect $\widehat a=m+1$ wraps to
$j+p$ itself.  Thus any nonzero tail contribution to
$K_{I(A',B'),\Sigma(A,B)}$ uses a $(p-j)$-subset $R$ of
$J_{B'}$, or, in the exceptional case, of $J_{B'}\cup\{p\}$.  Every
$(p-j)$-subset $R$ determines a $j$-subset $B_R$ by $J_{B_R}=R$.
If $R=J_{B'}$, then $B_R=B'$.  Otherwise the exceptional point $p$ has
replaced one element of $J_{B'}$, which means that $B_R$ is obtained from
$B'$ by replacing its smallest element $1$ by a larger element; hence
$B'\preceq B_R$.

Complementation followed by the reversal $q\mapsto p+1-q$ preserves Gale
order in the form
\[
 B_R\preceq B
 \quad\Longleftrightarrow\quad
 J_{B_R}\preceq J_B.
\]
Therefore \eqref{eq:upper-minor-support} implies
$B_R\preceq B$, and hence $B'\preceq B$.
\end{proof}

We now evaluate the diagonal block for a fixed $B$.

\begin{lemma}\label{lem:fixedB-block}
Fix a level $j$ and $B\in\binom{[p]}j$.  Multiply each column
$\sigma=\Sigma(A,B)$ by $e_{d_0}^{q(\sigma)}$ and by a sign chosen so that
its terminal pivot is $+1$.  In the row order induced by the same terminal
pivots, the diagonal fixed-$B$ block has determinant $1$.
\end{lemma}

\begin{proof}
If $j=0$, the sole block has entry $1$ by
Lemma~\ref{lem:plucker-column}.  Assume henceforth that $j\ge1$.
For $a\in[m]$, define
\[
 \phi_B(a)\defeq
 \begin{cases}
 m+1,&a=1\text{ and }1\in B,\\
 a,&\text{otherwise},
 \end{cases}
 \qquad
 r_a\defeq j+1-\phi_B(a),
\]
and put
\[
 \pi(r)\defeq
 \begin{cases}
 r,&r>0,\\
 d_0+r,&r\le0.
 \end{cases}
\]
Normalize the companion vectors by
\begin{equation}\label{eq:cbar}
 \bar c(r)\defeq
 \begin{cases}
 c(r),&r>0,\\
 (-1)^{d_0+1}e_{d_0}c(r),&r\le0.
 \end{cases}
\end{equation}
Under \eqref{eq:terminal-specialization}, one has
$\bar c(r)=\mathbf e_{\pi(r)}$ for every $r$ occurring here.

For a row state with the same $B$, the proof of
Theorem~\ref{thm:shell-gale} shows that the only tail minor contributing to
the diagonal $B$-block is
$\det\mathsf U[J_B,J_B]=1$.  Indeed, in the exceptional seam case any other
choice replaces an element of $J_B$ by $p$, which is strictly larger in
Gale order and therefore cannot contribute to the diagonal block.  Hence,
up to fixed row and column signs, this block is the $j$th exterior compound
of the $m\times m$ matrix
\begin{equation}\label{eq:VjB}
 (V_{j,B})_{a',a}
 \defeq\bigl(\bar c(r_a)\bigr)_{\pi(r_{a'})},
 \qquad a,a'\in[m].
\end{equation}
The column factor in \eqref{eq:cbar} is exactly
$e_{d_0}^{q(\Sigma(A,B))}$, up to the sign already absorbed in the terminal
normalization.

Put
\[
 \epsilon_B\defeq\mathbf1_{\{1\in B\}},
 \qquad
 n\defeq m-j+\epsilon_B.
\]
Here $0\le n\le m$.
After a simultaneous permutation of rows and columns, the values $r_a$ are
\[
 1-n,2-n,\ldots,m-n.
\]
Since $c(i-n)=C_q^{-n}\mathbf e_i$ for $i\in[m]$, before the normalization
\eqref{eq:cbar} the matrix in \eqref{eq:VjB} is, up to the row permutation
that puts $R$ in increasing order,
\[
 C_q^{-n}[R,[m]],
 \qquad
 R\defeq\{\pi(1-n),\ldots,\pi(m-n)\}.
\]
Its complementary row set is the ordinary interval
\[
 R^c=\{m+1-n,\ldots,m+p-n\}.
\]
Jacobi's complementary-minor identity gives
\begin{equation}\label{eq:V-jacobi}
 \det C_q^{-n}[R,[m]]
 =\pm
 \frac{\det C_q^n[\{m+1,\ldots,m+p\},R^c]}
      {(\det C_q)^n}.
\end{equation}
For $1\le s\le p$,
\[
 C_q^n\mathbf e_{m+s-n}=\mathbf e_{m+s};
\]
the indices run from $m+s-n\ge1$ to $m+s\le d_0$, so no companion wrap
is encountered.  Thus the numerator in
\eqref{eq:V-jacobi} is $1$, while $\det C_q=e_{d_0}$.  Exactly $n$ of the
integers $1-n,\ldots,m-n$ are nonpositive, so the normalization
\eqref{eq:cbar} cancels the factor $e_{d_0}^{-n}$.  Consequently
$\det V_{j,B}=\pm1$.  At the terminal specialization $V_{j,B}=I_m$ in the
corresponding order, so the sign is $+1$.

Finally,
\[
 \det\bigl(\bigwedge^jV_{j,B}\bigr)
 =(\det V_{j,B})^{\binom{m-1}{j-1}}=1
\]
for $j\ge1$.  The fixed row and column signs have product $+1$ in the
determinant, since both the normalized block and the compound become the
identity at the terminal specialization.  This proves the claim.
\end{proof}

\begin{theorem}\label{thm:detK}
In the Laurent coefficient ring $\mathcal R$,
\begin{equation}\label{eq:detK-exact}
 \det K=\pm e_{d_0}^{-E},
 \qquad
 E=m\binom{d_0-2}{p-1}.
\end{equation}
Equivalently,
\begin{equation}\label{eq:detK-band}
 \det K
 =\pm\left((-1)^{d_0}\frac{a_{-m}}{a_p}\right)^{-E}.
\end{equation}
In particular, $K$ is invertible at every genuine-band specialization
$a_{-m}a_p\ne0$.
\end{theorem}

\begin{proof}
Reorder the rows by the terminal bijection of
Theorem~\ref{thm:terminal-invertibility}.  For each state $\sigma$, multiply
its column by $e_{d_0}^{q(\sigma)}$ and choose the sign that makes its
terminal pivot equal to $1$.  By Theorem~\ref{thm:shell-gale}, the resulting
matrix is block upper triangular first by level and then, inside each level,
by Gale order on $B$.  Lemma~\ref{lem:fixedB-block} says that every diagonal
fixed-$B$ block has determinant $1$.  Hence the reordered, terminally
normalized matrix has determinant $1$.  Undoing the row permutation and
the chosen column signs gives
\[
 \det K=\pm e_{d_0}^{-\sum_\sigma q(\sigma)}.
\]
Equation~\eqref{eq:qsum} gives $\sum_\sigma q(\sigma)=E$, proving
\eqref{eq:detK-exact}.  Formula \eqref{eq:detK-band} follows from
$e_{d_0}=(-1)^{d_0}a_{-m}/a_p$.
\end{proof}

\begin{remark}
The two exponents $q_*(\sigma)$ and $q(\sigma)$ have different roles.
For $m=p=2$ and $\sigma=\Sigma(\{1\},\{1\})$,
\[
 K_{\{1,2\},\Sigma(\{1\},\{1\})}
 =\frac{e_3^2-e_2e_4}{e_4^2}.
\]
Here $y_1=-1$, so $q_*(\sigma)=2$ while $q(\sigma)=1$.
The pole of this entry has order two and attains the bound in
Lemma~\ref{lem:controlled-pole}. The normalization by $e_4^{q(\sigma)}$
used in the determinant proof therefore need not clear the denominators
of an entire column. The determinant itself has pole order $E=4$.
\end{remark}

\section{Hankel symmetrizer and explicit similarity}\label{sec:similarity}

Normalize
\[
 \kappa_r=\frac{a_{r-m}}{a_p}\quad(0\le r<d_0),
 \qquad
 \kappa_{d_0}=1,
\]
and put $\kappa_r=0$ for $r>d_0$.  Define the $d_0\times d_0$ Hankel matrix
\begin{equation}\label{eq:HankelH}
 H=(\kappa_{i+j+1})_{0\le i,j<d_0}.
\end{equation}
The compatibility of Hankel matrices with companion matrices in the form
$HC_f^{\mathsf T}=C_fH$ goes back at least to Fiedler
\cite{Fiedler1985}; see also \cite{LuoHill2015}.  We record the particular
normalization needed here.

\begin{lemma}\label{lem:companion-symmetrizer}
The matrix $H$ satisfies
\begin{equation}\label{eq:companion-symmetrizer}
 C_qH=HC_q^{\mathsf T},
 \qquad
 \det H=(-1)^{d_0(d_0-1)/2}.
\end{equation}
Hence $H^{(p)}=\bigwedge^pH$ satisfies
\begin{equation}\label{eq:compound-symmetrizer}
 T H^{(p)}=H^{(p)}T^{\mathsf T}.
\end{equation}
\end{lemma}

\begin{proof}
The entries $\kappa_0,\ldots,\kappa_{d_0-1},1$ are precisely the
coefficients of the monic polynomial $q(z)/a_p$.  Direct multiplication by
the Frobenius companion shifts the Hankel indices on both sides of
$C_qH=HC_q^{\mathsf T}$; the terminal row/column equality is exactly the
companion relation supplied by these coefficients.  Reversing the columns of
\eqref{eq:HankelH} produces a triangular matrix with all diagonal entries
$\kappa_{d_0}=1$, giving the determinant formula.  Taking $p$th exterior
powers and using \eqref{eq:compound-transfer} gives
\eqref{eq:compound-symmetrizer}.
\end{proof}

Let $D$ be the diagonal sign matrix on row-column states defined by
\begin{equation}\label{eq:signature-sign}
 D_{\sigma,\sigma}=(-1)^{\sum_t x_t+\sum_t y_t}.
\end{equation}

\begin{lemma}\label{lem:transpose-intertwining}
Throughout the genuine-band locus, put
\[
 B\defeq K^{-\mathsf T}D.
\]
Then
\begin{equation}\label{eq:BQT}
 BQ=T^{\mathsf T}B.
\end{equation}
\end{lemma}

\begin{proof}
Write Theorem~\ref{thm:maya-expansion} in vector form, with
$U(n)=(U_I(n))_I$ and $M(n)=(M_\sigma(n))_\sigma$:
\begin{equation}\label{eq:vector-maya}
 (-1)^{np}a_p^{-n}D M(n)=K^{\mathsf T}U(n).
\end{equation}
For $n\ge1$, the matrix $R(n)$ from its proof satisfies
\begin{equation}\label{eq:Rshift}
 R(n+1)=R(n)C_q,
\end{equation}
so taking maximal minors gives
\begin{equation}\label{eq:Ushift}
 U(n+1)=\bigl(\bigwedge^pC_q\bigr)^{\mathsf T}U(n).
\end{equation}
Together with $M(n+1)=QM(n)$, comparison of \eqref{eq:vector-maya} at
$n$ and $n+1$ shows that
\[
 \bigl(DQD\,K^{\mathsf T}-K^{\mathsf T}T^{\mathsf T}\bigr)U(n)=0
\]
for every $n$ in the common range of the boundary states.

Put $d:=\binom{d_0}{p}$. On the open set where the $d$ root products
are distinct and the Widom coefficients are nonzero, the principal
coordinate $U_{[p]}(n)=(-1)^{np}a_p^{-n}\det A_n$ is a sum of $d$
distinct nonzero exponentials with nonzero coefficients
\cite{Widom1958}. By Vandermonde invertibility its minimal recurrence
order is $d$, even after discarding any finite prefix. A dependence among
$d$ consecutive $U(n)$ would propagate by \eqref{eq:Ushift} and give a
recurrence of smaller order for this coordinate. Thus these vectors span,
and we obtain
\begin{equation}\label{eq:pre-BQT}
 DQD\,K^{\mathsf T}=K^{\mathsf T}T^{\mathsf T}
\end{equation}
on a nonempty Zariski-open set.  Both sides are rational functions of the
symbol coefficients, so \eqref{eq:pre-BQT} is an identity over the
coefficient field.  Multiplying by $K^{-\mathsf T}$ gives
\eqref{eq:BQT} wherever $K$ is invertible.
\end{proof}

\begin{theorem}
\label{thm:explicit-similarity}
Let $Q$ be the determinant row-column transfer matrix and
$T=(-1)^pa_p\bigwedge^pC_q$.  On the genuine-band locus, the matrix
\begin{equation}\label{eq:explicit-A}
 A=H^{(p)}K^{-\mathsf T}D
\end{equation}
satisfies
\begin{equation}\label{eq:AQT}
 AQ=TA.
\end{equation}
Moreover,
\begin{equation}\label{eq:detA-generic}
 \det A=\pm(\det K)^{-1}.
\end{equation}
In particular, $A$ gives a similarity throughout the genuine-band locus.
\end{theorem}

\begin{proof}
By Lemma~\ref{lem:transpose-intertwining},
$K^{-\mathsf T}DQ=T^{\mathsf T}K^{-\mathsf T}D$.  Multiplying on the left
by $H^{(p)}$ and using \eqref{eq:compound-symmetrizer} gives
\[
 H^{(p)}K^{-\mathsf T}DQ
 =H^{(p)}T^{\mathsf T}K^{-\mathsf T}D
 =T H^{(p)}K^{-\mathsf T}D,
\]
which is \eqref{eq:AQT}.  The standard exterior-power identity gives
\[
 \det H^{(p)}=(\det H)^{\binom{d_0-1}{p-1}}=\pm1,
\]
and $\det D=\pm1$, proving \eqref{eq:detA-generic}.
\end{proof}

\begin{corollary}\label{cor:global-similarity}
The matrix $A$ in \eqref{eq:explicit-A} satisfies
\[
 \det A=\pm e_{d_0}^{E}
 =\pm\left(\frac{a_{-m}}{a_p}\right)^E
\]
up to the fixed parity sign.  Hence \eqref{eq:AQT} is a global similarity on
every genuine-band specialization.
\end{corollary}

\begin{proof}
Combine \eqref{eq:detA-generic} with Theorem~\ref{thm:detK} and
$e_{d_0}=(-1)^{d_0}a_{-m}/a_p$.
\end{proof}

The ordinary boundary transfer of
\cite[Lemma~4.9]{AlekseyevKhomovskyVaporisation2026} makes this coordinate
comparison concrete for fixed-corner ancestors.  The forward companion in
that construction is $C_q^{\mathsf T}$, so the transpose intertwiner $B$
already has the required orientation.  Weighting its initial Pl\"ucker
column by the eliminated determinant removes the auxiliary leading-block
invertibility condition.

\begin{corollary}\label{cor:fixed-corner-boundary}
Let $r\ge1$ and let $M_n\defeq T_n(c)+E_n$ be a coherent ordinary family, where
\[
 c(z)\defeq\sum_{s=-r}^r c_s z^s,\qquad
 T_n(c)\defeq(c_{j-i})_{i,j=1}^n,
\]
and $E_n$ is the leading section of a fixed matrix supported in a northwest
$b\times b$ corner.  The entries need not be symmetric.  Fix an integer
$k_0\ge b$ and assume $c_{-r}c_r\ne0$.  Specialize the row-column transfer
$Q$, finite-Maya matrix $K$, and sign matrix $D$ to $m=p=r$ and $a_s=c_s$,
and put
\[
 q(z)\defeq z^r c(z),\qquad
 \gamma\defeq(-1)^r c_r,\qquad B\defeq K^{-\mathsf T}D.
\]
Set $c_s\defeq0$ outside $[-r,r]$, and define
\[
 R_c\defeq(c_{r+j-i})_{i,j=1}^r,\qquad
 L_c\defeq\operatorname{diag}(I_r,-R_c^{-1}),\qquad
 P\defeq\begin{pmatrix}0&I_r\end{pmatrix}.
\]
For $I\in\binom{[2r]}r$, let
\[
 A_I\defeq I\cap[r],\qquad
 B_I\defeq\{i-r:i\in I,\ i>r\},\qquad
 J_I\defeq[r]\setminus A_I,
\]
and put
\[
 \varepsilon_I\defeq
 (-1)^{\sum_{a\in A_I}a+|A_I|(|A_I|+1)/2}.
\]
Write $k_0+S\defeq\{k_0+s:s\in S\}$ for a translated index set.
Define a column $w$ of length $\binom{2r}{r}$ by the signed bordered minors
\begin{equation}\label{eq:fixed-corner-bordered-column}
 w_I\defeq\varepsilon_I\det M_{k_0+r}
 \bigl[[k_0]\cup(k_0+B_I),\ [k_0]\cup(k_0+J_I)\bigr],
\end{equation}
where row and column sets are in increasing order.  In the standard
increasing-subset exterior bases, put
\begin{equation}\label{eq:fixed-corner-weighted-vectors}
 \widehat u\defeq(\bigwedge^rL_c)w,\qquad
 \widehat v\defeq B^{-1}\widehat u,\qquad
 \widehat\ell\defeq\gamma^r(\bigwedge^rP)B.
\end{equation}
Then
\begin{equation}\label{eq:fixed-corner-realization}
 \det M_{k_0+r+t}=\widehat\ell Q^t\widehat v\qquad(t\ge0).
\end{equation}
The weighted vectors are regular throughout $c_{-r}c_r\ne0$, including
singular $M_{k_0}$ and repeated roots of $q$.

On the chart
\begin{equation}\label{eq:fixed-corner-chart}
 c_{-r}c_r\det M_{k_0}\ne0,
\end{equation}
let $S_0$ be the Schur complement of $M_{k_0}$ in $M_{k_0+r}$ and define
\begin{equation}\label{eq:fixed-corner-frames}
 V\defeq\begin{pmatrix}I_r\\-R_c^{-1}S_0\end{pmatrix}.
\end{equation}
Then $\widehat u=\det(M_{k_0})\bigwedge^rV$.  Equivalently, the original
boundary vectors
\begin{equation}\label{eq:fixed-corner-boundary-vectors}
 v\defeq B^{-1}\bigl(\bigwedge^rV\bigr),\qquad
 \ell\defeq\det(M_{k_0})\gamma^r\bigl(\bigwedge^rP\bigr)B
\end{equation}
satisfy $\det M_{k_0+r+t}=\ell Q^t v$ on
\eqref{eq:fixed-corner-chart}.
\end{corollary}

\begin{proof}
First work on \eqref{eq:fixed-corner-chart}.  Eliminating $M_{k_0}$ leaves
the Toeplitz bulk with a defect in its first $r\times r$ corner.  Its first
$r$ row equations, extended to the right with the bulk coefficients, read
\[
 S_0\begin{pmatrix}z_1\\\vdots\\z_r\end{pmatrix}
 +R_c\begin{pmatrix}z_{r+1}\\\vdots\\z_{2r}\end{pmatrix}=0.
\]
The matrix $R_c$ is lower triangular with diagonal $c_r$, so these
equations give exactly the initial frame $V$.  Put $C\defeq C_q^{\mathsf T}$
and $G\defeq\gamma\bigwedge^rC$.  The boundary determinant identity in
\cite[Lemma~4.9]{AlekseyevKhomovskyVaporisation2026} gives
\begin{align*}
 \det M_{k_0+r+t}
 &=\det(M_{k_0})\gamma^{r+t}\det(PC^tV)\\
 &=\det(M_{k_0})\gamma^r
   \bigl(\bigwedge^rP\bigr)G^t\bigl(\bigwedge^rV\bigr).
\end{align*}
By Lemma~\ref{lem:transpose-intertwining}, $BQ=GB$, and
Theorem~\ref{thm:detK} makes $B$ invertible whenever $c_{-r}c_r\ne0$.
Substitution of $G^t=BQ^tB^{-1}$ proves the formula with the boundary
vectors \eqref{eq:fixed-corner-boundary-vectors} on the stated chart.

To remove its leading-block restriction, expand the identity rows in
$\bigwedge^r\binom{I_r}{S_0}$.  Its $I$th coordinate is
$\varepsilon_I\det S_0[B_I,J_I]$.  The Schur-complement minor identity gives
\[
 \det M_{k_0+r}
 \bigl[[k_0]\cup(k_0+B_I),\ [k_0]\cup(k_0+J_I)\bigr]
 =\det(M_{k_0})\det S_0[B_I,J_I].
\]
Consequently
\begin{equation}\label{eq:fixed-corner-weighted-plucker}
 w=\det(M_{k_0})\bigwedge^r\begin{pmatrix}I_r\\S_0\end{pmatrix},
 \qquad
 \widehat u=\det(M_{k_0})\bigwedge^rV.
\end{equation}
This proves \eqref{eq:fixed-corner-realization} on
\eqref{eq:fixed-corner-chart}.  The bordered minors in $w$ are polynomial
in the matrix entries, $R_c^{-1}$ divides only by powers of $c_r$, and the
finite-Maya matrices are regular after inverting $c_{-r}c_r$.  Hence both
sides of \eqref{eq:fixed-corner-realization} are regular there.  The
identity over the universal coefficient ring extends to every
specialization with $c_{-r}c_r\ne0$, including singular $M_{k_0}$.  No
root separation is used.
\end{proof}

The weighted normalization removes the auxiliary corner-elimination
denominator for an ordinary ancestor whose entries are already defined.
It does not remove poles in a rational construction of that ancestor from
independent two-layer data, or determine the minimal recurrence order.
The unweighted frame and vectors in
\eqref{eq:fixed-corner-frames}--\eqref{eq:fixed-corner-boundary-vectors}
need not extend across $\det M_{k_0}=0$.

Boundary changes at both ends can also be incorporated without changing the
bulk transfer.  The following construction extends the boundary-equation
argument of \cite[Lemma~4.9]{AlekseyevKhomovskyVaporisation2026} to fixed
corrections at both ends and uses no root-separation hypothesis.

\begin{corollary}\label{cor:two-corner-boundary}
Let $c(z)\defeq\sum_{h=-4}^{4}c_hz^h$ with $c_4=1$ and $c_{-4}\ne0$,
and let $L,R$ be fixed $2\times2$ matrices.  For $n\ge4$, embed them
respectively in the northwest and southeast corners as $L_n,R_n$, and put
\[
 \mathcal H_n(x,y)\defeq
 \det\bigl(T_n(c)+(x-1)L_n+(y-1)R_n\bigr).
\]
Specialize $Q,K,D$ to $m=p=4$ and $a_h=c_h$, and define
\[
 q(z)\defeq z^4c(z),\qquad
 C\defeq C_q^{\mathsf T},\qquad
 B\defeq K^{-\mathsf T}D,\qquad
 E\defeq\begin{pmatrix}0\\I_4\end{pmatrix}.
\]
Let $\mathbf e_1,\ldots,\mathbf e_8$ be the standard columns.  For a
$2\times2$ matrix $Z$ and a scalar $u$, define the row companions
\begin{align*}
 F_1(Z,u)&\defeq C-(u-1)\mathbf e_8
       (Z_{11}\mathbf e_5^{\mathsf T}+Z_{12}\mathbf e_6^{\mathsf T}),\\
 F_2(Z,u)&\defeq C-(u-1)\mathbf e_8
       (Z_{21}\mathbf e_4^{\mathsf T}+Z_{22}\mathbf e_5^{\mathsf T}),
\end{align*}
and set $\mathsf L_i(x)\defeq F_i(L,x)$ and
$\mathsf R_i(y)\defeq F_i(R,y)$ for $i=1,2$.  Then the boundary vectors
\begin{align}
 v(x)&\defeq B^{-1}\bigwedge^4
       \bigl(\mathsf L_2(x)\mathsf L_1(x)E\bigr),
       \label{eq:two-corner-initial}\\
 \ell(y)&\defeq\bigwedge^4
       \bigl(E^{\mathsf T}\mathsf R_2(y)\mathsf R_1(y)\bigr)B
       \label{eq:two-corner-terminal}
\end{align}
satisfy
\begin{equation}\label{eq:two-corner-realization}
 \mathcal H_n(x,y)=\ell(y)Q^{n-4}v(x)\qquad(n\ge4).
\end{equation}
Their entries are polynomial in $x,y,L,R$ for fixed bulk, and their common
state dimension is $\binom84=70$.  The identity allows repeated roots of
$q$ and arbitrary $x,y,L,R$.
\end{corollary}

\begin{proof}
The ordinary row equation advances
$(z_{i-4},\ldots,z_{i+3})$ by $C$.  The first two perturbed row equations
replace $C$ by $\mathsf L_1(x),\mathsf L_2(x)$, and the last two replace it
by $\mathsf R_1(y),\mathsf R_2(y)$.  With
$z_{-3}=\cdots=z_0=0$, the initial frame is $E$, so the final four
coordinates are obtained by
\[
 P_n(x,y)\defeq E^{\mathsf T}\mathsf R_2(y)\mathsf R_1(y)
 C^{n-4}\mathsf L_2(x)\mathsf L_1(x)E.
\]
The map from $(z_1,\ldots,z_{n+4})$ to the first four coordinates and
the $n$ row residuals has determinant one: each row has final coefficient
$c_4=1$.  Replacing the initial coordinates by the final four coordinates
multiplies this determinant by $\det P_n$; moving either block of four
coordinates past the $n$ residuals has sign $(-1)^{4n}=1$.  The resulting
map has determinant $\mathcal H_n(x,y)$.  Thus
$\mathcal H_n(x,y)=\det P_n(x,y)$, with no minor invertibility condition.
Taking fourth exterior powers and using
$BQ=(\bigwedge^4C)B$ gives \eqref{eq:two-corner-realization}.
The four row companions are polynomial in the boundary parameters, and
the proof uses no spectral decomposition.
\end{proof}

\section{Position-dependent bands and moving finite-Maya coordinates}
\label{sec:nonautonomous}

Let $\mathbb K$ be a field containing the diagonal data.  Following the
position convention of the companion Toeplitz paper, write
\begin{equation}\label{eq:position-dependent-band}
 \mathcal T_n\defeq
 \bigl(a_{j-i}[\min(i,j)]\bigr)_{1\le i,j\le n},
 \qquad a_{-m}[k]a_p[k]\ne0
\end{equation}
for every index in the coefficient windows under consideration.  Thus a
positive or negative diagonal is indexed by the smaller row or column
index.  Write $\mathcal T$ for the underlying coherent band array.
The companion paper proves that the normalized row-column state
set is the same finite set as in the constant case and that its evolution
is a sparse cocycle $Q[k]$ \cite{AlekseyevKhomovskyToeplitz2026}.
We use that state construction and its Laplace transitions as inputs.
The constructions below give moving finite-Maya intertwiners for $p=2,3$;
the elementary $p=1$ case is recorded after the $p=2$ construction.

\subsection{The canonical moving companion}

The transpose-kernel equation specifies both the coefficients and the time
orientation of the companion.

\begin{proposition}
\label{prop:position-companion}
Put $d\defeq m+p$ and define
\begin{equation}\label{eq:moving-rho-general}
 \rho_i^{(p)}[k]\defeq \frac{a_{-m+i}[k]}{a_p[k+m-i]}
 \quad(0\le i\le m),
 \qquad
 \rho_{m+r}^{(p)}[k]\defeq \frac{a_r[k-r]}{a_p[k-r]}
 \quad(1\le r<p).
\end{equation}
Let $C_p[k]$ be the $d\times d$ Frobenius companion determined by
\begin{equation}\label{eq:moving-companion}
 C_p[k]\mathbf e_d\defeq
 -\sum_{i=0}^{d-1}\rho_i^{(p)}[k]\mathbf e_{i+1},
 \qquad C_p[k]\mathbf e_i\defeq \mathbf e_{i+1}\quad(1\le i<d).
\end{equation}
If $x$ satisfies $\mathcal T^{\mathsf T}x=0$ locally, put
\[
 y_j\defeq a_p[j]x_j,\qquad
 u_k\defeq (y_{k+m},y_{k+m-1},\ldots,y_{k-p+1})^{\mathsf T}.
\]
Then
\begin{equation}\label{eq:position-companion-evolution}
 u_{k-1}=C_p[k]^{\mathsf T}u_k.
\end{equation}
\end{proposition}

\begin{proof}
The $k$th equation of $\mathcal T^{\mathsf T}x=0$ is
\[
 \sum_{s=1}^{p}a_s[k-s]x_{k-s}
 +a_0[k]x_k
 +\sum_{r=1}^{m}a_{-r}[k]x_{k+r}=0.
\]
After the substitution $y_j=a_p[j]x_j$, this becomes
\begin{equation}\label{eq:position-normalized-recurrence}
 y_{k-p}
 +\sum_{s=1}^{p-1}\frac{a_s[k-s]}{a_p[k-s]}y_{k-s}
 +\frac{a_0[k]}{a_p[k]}y_k
 +\sum_{r=1}^{m}\frac{a_{-r}[k]}{a_p[k+r]}y_{k+r}=0.
\end{equation}
The first $d-1$ components of $C_p[k]^{\mathsf T}u_k$ shift the displayed
window, and its last component is the value of $y_{k-p}$ given by this
relation.  This proves \eqref{eq:position-companion-evolution}.
\end{proof}

\subsection{Moving coordinates for \texorpdfstring{$p=2$}{p=2}}

For the remainder of this subsection put $p\defeq 2$ and $d\defeq m+2$.  At cut $k$
define the frozen staggered symbol
\begin{equation}\label{eq:p2-frozen-symbol}
 b_s[k]\defeq
 \begin{cases}
 a_s[k+s],&-m\le s<0,\\
 a_0[k],&s=0,\\
 a_s[k-1],&s=1,2.
 \end{cases}
\end{equation}
Let $F[k]$, $K[k]$, and $H[k]$ be respectively the companion, finite-Maya
matrix, and Hankel symmetrizer obtained from the autonomous constructions of
Sections~\ref{sec:maya} and \ref{sec:similarity} after substituting the
coefficients $b_s[k]$.  The sign matrix $D$ is independent of $k$; put
\[
 W[k]\defeq K[k]D,
 \qquad
 A^{\mathrm{fr}}[k]\defeq H[k]^{(2)}W[k]^{-\mathsf T}.
\]
Write
\[
 c_k(r)\defeq F[k]^{r-1}\mathbf e_1,
 \qquad
 v_k\defeq \mathbf e_3+\frac{a_1[k-1]}{a_2[k-1]}\mathbf e_2.
\]

Define a backward fundamental map $G[k]:\mathbb K^d\to\mathbb K^d$ by
\begin{align}
 G[k]c_{k+1}(r)&=c_k(r+1),
 &&2-m\le r\le1,\label{eq:p2-G-shift}\\
 a_2[k]G[k]\mathbf e_2
 &=a_2[k-1]v_k-a_1[k]\mathbf e_2,
 \label{eq:p2-G-e2}\\
 a_2[k]G[k]v_{k+1}
 &=-\sum_{s=-m}^{0}a_s[k+s+1]c_k(s+2).
 \label{eq:p2-G-v}
\end{align}
The displayed domain vectors form a basis, so these equations determine
$G[k]$ uniquely.

\begin{theorem}
\label{thm:nonautonomous-p2}
With the notation above,
\begin{equation}\label{eq:p2-dual-intertwiner}
 a_2[k]\bigl(\bigwedge^2G[k]\bigr)W[k+1]
 =W[k]Q[k]^{\mathsf T}.
\end{equation}
Consequently, if
\begin{equation}\label{eq:p2-weighted-companion}
 C^{\mathrm w}[k]\defeq H[k+1]G[k]^{\mathsf T}H[k]^{-1},
\end{equation}
then
\begin{equation}\label{eq:p2-direct-weighted}
 A^{\mathrm{fr}}[k+1]Q[k]
 =a_2[k]\bigl(\bigwedge^2C^{\mathrm w}[k]\bigr)A^{\mathrm{fr}}[k].
\end{equation}
Moreover there is an explicit finite moving Krylov gauge $S[k]$ for which
\begin{equation}\label{eq:p2-krylov-gauge}
 S[k+1]^{-1}C^{\mathrm w}[k]S[k]=C_2[k],
\end{equation}
where $C_2[k]$ is the canonical companion of
Proposition~\ref{prop:position-companion}.  Thus
\begin{equation}\label{eq:p2-canonical-intertwiner}
 \widetilde A^{(m,2)}[k]
 \defeq \bigl(\bigwedge^2S[k]^{-1}\bigr)A^{\mathrm{fr}}[k]
\end{equation}
satisfies
\begin{equation}\label{eq:nonauto-p2}
 \widetilde A^{(m,2)}[k+1]Q[k]
 =a_2[k]\bigl(\bigwedge^2C_2[k]\bigr)\widetilde A^{(m,2)}[k].
\end{equation}
All matrices in \eqref{eq:nonauto-p2} are invertible on the
genuine-band locus.
\end{theorem}

\begin{proof}
For $p=2$, Lemma~\ref{lem:plucker-column} reduces the columns of $W[k]$ to
four families.  Here $P$ is the level-zero state; $X_r$ and $Y_r$ are the level-one
states with $B=\{1\}$ and $B=\{2\}$, respectively, whose column tail is
$y_1=r$; and $Z_{r,s}$ is the level-two state with $B=\{1,2\}$ and column
tails $r<s$.  Their wedge columns are
\begin{align*}
 w_P(k)&=\mathbf e_1\wedge\mathbf e_2,\\
 w_{X_r}(k)&=(-1)^{r+1}c_k(r)\wedge\mathbf e_2,
 &&1-m\le r\le0,\\
 w_{Y_r}(k)&=(-1)^{r+1}c_k(r)\wedge v_k,
 &&2-m\le r\le1,\\
 w_{Z_{r,s}}(k)&=(-1)^{r+s+1}c_k(r)\wedge c_k(s),
 &&2-m\le r<s\le1.
\end{align*}
Substitution of \eqref{eq:p2-G-shift}--\eqref{eq:p2-G-v} into these four
families gives exactly the four corresponding Laplace-transition families of
the sparse row-column cocycle $Q[k]$ quoted from the companion Toeplitz
paper.  This proves \eqref{eq:p2-dual-intertwiner}.  Transposing that identity and
multiplying by the inverse-transpose coordinate matrices gives
\[
 W[k+1]^{-\mathsf T}Q[k]
 =a_2[k]\bigl(\bigwedge^2G[k]^{\mathsf T}\bigr)W[k]^{-\mathsf T}.
\]
Multiplication by $H[k+1]^{(2)}$ and insertion of
$H[k]^{(2)}\bigl(H[k]^{(2)}\bigr)^{-1}$ yield the weighted direct relation
\eqref{eq:p2-direct-weighted}, with the companion
\eqref{eq:p2-weighted-companion}.

For completeness, the gauge in \eqref{eq:p2-krylov-gauge} is finite and
constructive.  Put $s_{d,k}\defeq \mathbf e_d$ and recursively
\begin{equation}\label{eq:p2-S-columns}
 s_{j,k}\defeq C^{\mathrm w}[k]^{-1}s_{j+1,k+1},
 \qquad j=d-1,d-2,\ldots,1,
\end{equation}
and set $S[k]\defeq [s_{1,k}\ \cdots\ s_{d,k}]$.  The recursion makes the first $d-1$ columns of
$S[k+1]^{-1}C^{\mathrm w}[k]S[k]$ the Frobenius shifts.  We verify the
last column and invertibility directly.  Put
\[
 \kappa_i[k]\defeq \frac{b_{i-m}[k]}{b_2[k]}\quad(0\le i\le d),
 \qquad
 P_k(z)\defeq \sum_{i=0}^{m-1}\kappa_i[k]z^i.
\]
Let $\tau_r[k]$ and $\eta_r[k]$ be the coefficients of $z^r$ in
$P_{k+1}(z)/P_k(z)$ and $P_k(z)^{-1}$, respectively.  These formal series
are defined because $\kappa_0[k]\ne0$.  The defining equations for $G[k]$
and the Hankel identity give
\begin{align*}
 \mathbf e_i^{\mathsf T}C^{\mathrm w}[k]
 &=\sum_{j=1}^{i-1}\tau_{i-j-1}[k]\mathbf e_j^{\mathsf T}
   -\kappa_{i-1}[k+1]\mathbf e_d^{\mathsf T},
 &&1\le i\le m,\\
 \mathbf e_{m+1}^{\mathsf T}C^{\mathrm w}[k]
 &=\frac{a_2[k-1]}{a_2[k]}\mathbf e_m^{\mathsf T}
   -\frac{a_0[k]}{a_2[k]}\mathbf e_d^{\mathsf T},\\
 \mathbf e_d^{\mathsf T}C^{\mathrm w}[k]
 &=\mathbf e_{m+1}^{\mathsf T}
   -\frac{a_1[k-1]}{a_2[k-1]}\mathbf e_d^{\mathsf T}.
\end{align*}
Here and below an empty sum is zero.  To check these row formulas, use
\begin{align*}
 c_k(1-h)^{\mathsf T}H[k]^{-1}
 &=-\sum_{i=1}^{h}\eta_{h-i}[k]\mathbf e_i^{\mathsf T}
 &&(1\le h\le m-1),\\
 \mathbf e_1^{\mathsf T}H[k]^{-1}&=\mathbf e_d^{\mathsf T},\\
 \mathbf e_2^{\mathsf T}H[k]^{-1}
 &=\mathbf e_{m+1}^{\mathsf T}-\kappa_{m+1}[k]\mathbf e_d^{\mathsf T},\\
 v_k^{\mathsf T}H[k]^{-1}
 &=\mathbf e_m^{\mathsf T}-\kappa_m[k]\mathbf e_d^{\mathsf T}.
\end{align*}
The first identity follows by backward companion multiplication; the last
three follow from the last row of $F[k]$ and the Hankel symmetrizer.
Substitution in \eqref{eq:p2-G-shift} gives the first $m-1$ rows and the
last row of $C^{\mathrm w}[k]$.  Equation~\eqref{eq:p2-G-e2} gives row
$m+1$ after cancellation of its $a_1[k]$ terms.  In
\eqref{eq:p2-G-v}, the $a_0[k+1]$ terms cancel, and
$P_k(z)\sum_r\tau_r[k]z^r=P_{k+1}(z)$ gives row $m$.

The shift pivots $\tau_0[k]=\kappa_0[k+1]/\kappa_0[k]$ and
$a_2[k-1]/a_2[k]$, together with the corner entry $-\kappa_0[k+1]$,
are nonzero.  Hence $C^{\mathrm w}[k]$ is invertible.  Its displayed
shape makes the recursively constructed $S[k]$ lower triangular, with
\[
 S_{jj}[k]
 =\frac{a_2[k+m-j]}{a_2[k-1]}
   \frac{a_{-m}[k-m]}{a_{-m}[k-j]}
 \quad(1\le j\le m),
 \qquad
 S_{m+1,m+1}[k]=S_{d,d}[k]=1.
\]
Indeed, these are the inverse products of the consecutive shift pivots in
\eqref{eq:p2-S-columns}.  Thus $S[k]$ is invertible on the genuine-band
locus; it need not be diagonal.

Now let $z_k=(z_{1,k},\ldots,z_{d,k})^{\mathsf T}$ satisfy the local dual
equation $z_k=C^{\mathrm w}[k]^{\mathsf T}z_{k+1}$, and define
$y_n\defeq z_{d,n+2}$.  The last two shift columns give
\[
 z_{m+1,k}=y_{k-1},
 \qquad
 z_{m,k}=\frac{a_2[k-1]}{a_2[k]}y_k.
\]
For $1\le\ell\le m$, put
\[
 V_{\ell,k}\defeq \sum_{i=\ell}^{m}\kappa_{i-\ell}[k]z_{i,k}.
\]
The convolution identity for $P_k$ gives
\[
 V_{\ell,k}=V_{\ell+1,k+1}+\kappa_{m-\ell}[k]z_{m,k}
 \quad(\ell<m),
 \qquad
 V_{m,k}=\kappa_0[k]z_{m,k}.
\]
Iterating this finite identity and using the staggered definition of $b_s$
yields
\[
 V_{1,k+1}
 =\sum_{r=1}^{m}\kappa_{m-r}[k+r]z_{m,k+r}
 =\sum_{r=1}^{m}\frac{a_{-r}[k]}{a_2[k+r]}y_{k+r}.
\]
The last column of $C^{\mathrm w}[k]$ therefore gives precisely
\[
 y_{k-2}
 +\frac{a_1[k-1]}{a_2[k-1]}y_{k-1}
 +\frac{a_0[k]}{a_2[k]}y_k
 +\sum_{r=1}^{m}\frac{a_{-r}[k]}{a_2[k+r]}y_{k+r}=0,
\]
which is \eqref{eq:position-normalized-recurrence} for $p=2$.
Moreover \eqref{eq:p2-S-columns} gives
\[
 s_{j,k}^{\mathsf T}z_k=z_{d,k+d-j}=y_{k+m-j}.
\]
Thus $S[k]^{\mathsf T}z_k$ is exactly the canonical evaluation window
$u_{k-1}$, while $S[k+1]^{\mathsf T}z_{k+1}=u_k$.
The normalized recurrence identifies the remaining last column with
\eqref{eq:moving-companion}.  This proves \eqref{eq:p2-krylov-gauge}
and then \eqref{eq:nonauto-p2}.  Finally, Theorem~\ref{thm:detK}
applied to each frozen symbol shows that $W[k]$ is invertible whenever
$a_{-m}[k-m]a_2[k-1]\ne0$; the Hankel determinant and the displayed
diagonal of $S[k]$ give invertibility of the remaining gauges.
\end{proof}

\begin{remark}
For $p=1$ the row-column cocycle is already a weighted companion; a diagonal
moving gauge converts it to Proposition~\ref{prop:position-companion}.
Thus the first nontrivial exterior case is $p=2$, where
Theorem~\ref{thm:nonautonomous-p2} supplies the moving finite-Maya map.
\end{remark}

\subsection{Moving coordinates for \texorpdfstring{$p=3$}{p=3}}

Put $p\defeq 3$ and $d\defeq m+3$.  We now give the uniform closed
construction.  Write
$\rho_i[k]\defeq \rho_i^{(3)}[k]$, so explicitly
\begin{equation}\label{eq:rho-p3}
 \rho_i[k]=\frac{a_{-m+i}[k]}{a_3[k+m-i]}\quad(0\le i\le m),
 \qquad
 \rho_{m+1}[k]=\frac{a_1[k-1]}{a_3[k-1]},\qquad
 \rho_{m+2}[k]=\frac{a_2[k-2]}{a_3[k-2]}.
\end{equation}
For $h\in\{1,2,3\}$ and $0\le r\le m-h$, set
\begin{equation}\label{eq:Xrh-p3}
 X_r^{(h)}[k]\defeq \sum_{i=0}^{m-h-r}\rho_i[k-r-1]\mathbf e_{i+r+1}.
\end{equation}
Empty ranges are omitted.  Also define
\begin{align}
 r_0[k]&\defeq \rho_{m+1}[k]\mathbf e_{m+1}+\mathbf e_{m+3},\notag\\
 r_1[k]&\defeq \rho_{m+2}[k]\mathbf e_{m+2}+\mathbf e_{m+3},\label{eq:p3-r}\\
 v_0[k]&\defeq \rho_m[k]\mathbf e_m+\rho_{m+2}[k]\mathbf e_{m+2}+\mathbf e_{m+3},\notag\\
 v_1[k]&\defeq \rho_{m+1}[k]\mathbf e_{m+1}+\rho_{m+2}[k]\mathbf e_{m+2}+\mathbf e_{m+3},\label{eq:p3-v}\\
 w[k]&\defeq \rho_m[k]\mathbf e_m+\rho_{m+1}[k]\mathbf e_{m+1}
       +\rho_{m+2}[k]\mathbf e_{m+2}+\mathbf e_{m+3},\label{eq:p3-w}\\
 z[k]&\defeq \rho_{m+1}[k+1]\mathbf e_m+\rho_{m+2}[k+1]\mathbf e_{m+1}+\mathbf e_{m+2}.\label{eq:p3-z}
\end{align}
For $m\ge2$ put
\begin{align}
 u[k]&\defeq \rho_{m-1}[k]\mathbf e_{m-1}+w[k],\label{eq:p3-u}\\
 \upsilon[k]&\defeq \rho_m[k+1]\mathbf e_{m-1}+\rho_{m+1}[k+1]\mathbf e_m
 +\rho_{m+2}[k+1]\mathbf e_{m+1}+\mathbf e_{m+2}.\label{eq:p3-upsilon}
\end{align}

The level-three states to which $u[k]$ and $\upsilon[k]$ contribute
exist only for $m\ge3$.

For a level-$j$ state $\Sigma(A,B)$ retain the twist $\widehat A$ from
\eqref{eq:sigmaAB} and put
\begin{equation}\label{eq:YAB-p3}
 Y(A,B)\defeq \{j+1-\widehat a:\widehat a\in\widehat A\}.
\end{equation}
The elements of $Y(A,B)$ are ordered increasingly in wedge products.
For nonempty $B\subseteq[3]$, define $\psi_B(y;k)$ and the fixed tail
$\tau_B$ by
\[
\begin{array}{c|c|c}
 B&\psi_B(y;k)&\tau_B\\ \hline
 1&X_{-y}^{(1)}[k]&\mathbf e_{m+1}\wedge\mathbf e_{m+2}\\
 2&r_0[k]\ (y=1),\ X_{-y}^{(1)}[k]\ (y\le0)&\mathbf e_m\wedge\mathbf e_{m+2}\\
 3&r_1[k]\ (y=1),\ X_{-y}^{(1)}[k]\ (y\le0)&\mathbf e_m\wedge\mathbf e_{m+1}\\
 12&v_0[k]\ (y=1),\ X_{-y}^{(2)}[k]\ (y\le0)&\mathbf e_{m+1}\\
 13&v_1[k]\ (y=1),\ X_{-y}^{(2)}[k]\ (y\le0)&\mathbf e_m\\
 23&z[k]\ (y=2),\ w[k]\ (y=1),\ X_{-y}^{(3)}[k]\ (y\le0)&\mathbf e_{m-1}\\
 123&\upsilon[k]\ (y=2),\ u[k]\ (y=1),\ X_{-y}^{(3)}[k]\ (y\le0)&1.
\end{array}
\]
Here a string such as $23$ denotes $\{2,3\}$.  Set
\begin{equation}\label{eq:pAB-p3}
 p_{A,B}[k]\defeq \left(\mathop{\bigwedge}^{\nearrow}_{y\in Y(A,B)}
 \psi_B(y;k)\right)\wedge\tau_B,
 \qquad
 p_{\varnothing,\varnothing}[k]\defeq \mathbf e_{m+1}\wedge\mathbf e_{m+2}\wedge\mathbf e_{m+3}.
\end{equation}
The arrow denotes increasing $y$-order.  For $j=|B|$ define
\begin{equation}\label{eq:F-B-p3}
 F_B[k]\defeq \frac{\prod_{b\in B}a_3[k+j-b]}
 {\prod_{h=0}^{j-1}a_3[k+h]},\qquad F_\varnothing[k]\defeq 1.
\end{equation}
Thus, with the common cut $k$ suppressed on the left,
\begin{equation}\label{eq:F-B-p3-explicit}
 \begin{gathered}
 F_1=F_{12}=F_{123}=1,\qquad
 F_2=F_{13}=\frac{a_3[k-1]}{a_3[k]},\\
 F_3=\frac{a_3[k-2]}{a_3[k]},\qquad
 F_{23}=\frac{a_3[k-1]}{a_3[k+1]}.
 \end{gathered}
\end{equation}
Choose the time-independent orientation signs
$\varepsilon_{A,B}\in\{\pm1\}$ from the fixed state and compound orders:
when all diagonals are constant, the column below must agree with the
autonomous direct finite-Maya matrix of
Theorem~\ref{thm:explicit-similarity}.  Define the column matrix
\begin{equation}\label{eq:A-m3-columns}
 A^{(m,3)}_{\bullet,(A,B)}[k]
 \defeq \varepsilon_{A,B}F_B[k]p_{A,B}[k].
\end{equation}

\begin{theorem}
\label{thm:nonautonomous-p3}
For every $m\ge1$, the position-dependent row-column cocycle $Q[k]$ and the
canonical companion of Proposition~\ref{prop:position-companion} satisfy
\begin{equation}\label{eq:p3-moving-intertwiner}
 A^{(m,3)}[k+1]Q[k]
 =-a_3[k]\bigl(\bigwedge^3C_3[k]\bigr)A^{(m,3)}[k].
\end{equation}
At every genuine-band specialization, the matrix $A^{(m,3)}[k]$ is
invertible.  Its determinant is given explicitly in
Corollary~\ref{cor:detA-m3-moving}.  In the constant specialization it agrees,
up to one global orientation convention, with the autonomous direct
finite-Maya matrix of Theorem~\ref{thm:explicit-similarity}.
\end{theorem}

\begin{proof}
The proof is finite in the seven nonempty $B$-types and independent of $m$.
First, the companion shift gives the uniform identity
\begin{equation}\label{eq:X-shift-p3}
 C_3[k]X_r^{(h)}[k]
 =X_{r+1}^{(h)}[k+1]
  +\rho_{m-h-r}[k-r-1]\mathbf e_{m-h+1},
\end{equation}
for $h\in\{1,2,3\}$ and $0\le r\le m-h$, with the evident convention that
the first term is absent when $r=m-h$.  Put, only for this proof,
\[
 X_0^{(0)}[k+1]\defeq \sum_{i=0}^{m}\rho_i[k]\mathbf e_{i+1}.
\]
Direct substitution in \eqref{eq:moving-companion} gives, for the vectors defined at the given $m$,
\begin{align}
 C_3[k]w[k]&=-X_0^{(1)}[k+1],\notag\\
 C_3[k]u[k]&=-X_0^{(2)}[k+1],\label{eq:p3-special-shifts-a}\\
 C_3[k]z[k]&=v_1[k+1],\notag\\
 C_3[k]\upsilon[k]&=w[k+1],\label{eq:p3-special-shifts-b}\\
 C_3[k]v_0[k]&=-X_0^{(1)}[k+1]-\rho_{m+1}[k]\mathbf e_{m+2},\notag\\
 C_3[k]v_1[k]&=-X_0^{(0)}[k+1],\label{eq:p3-special-shifts-c}\\
 C_3[k]r_0[k]&=-X_0^{(0)}[k+1]-\rho_{m+2}[k]\mathbf e_d,\notag\\
 C_3[k]r_1[k]&=-X_0^{(0)}[k+1]-\rho_{m+1}[k]\mathbf e_{m+2}.
 \label{eq:p3-special-shifts-d}
\end{align}
Together with $C_3[k]\mathbf e_i=\mathbf e_{i+1}$, these are exactly the
vector identities needed by the row-column Laplace transitions for
$B=1,2,3,12,13,23,123$, respectively.  The principal row is the last-column
relation \eqref{eq:moving-companion} itself.

It remains to compare scalar coefficients.  Write $q_t\defeq a_3[t]$.  From
\eqref{eq:rho-p3},
\begin{equation}\label{eq:p3-coefficient-conversion}
 a_{-r}[t]=q_{t+r}\rho_{m-r}[t]\quad(0\le r\le m),
 \qquad
 a_1[t]=q_t\rho_{m+1}[t+1],
 \qquad
 a_2[t]=q_t\rho_{m+2}[t+2].
\end{equation}
Conjugating the sparse row-column transition rule quoted from the companion
Toeplitz paper by the state factors $F_B[k]$ in \eqref{eq:F-B-p3} and then
dividing by $q_k$ converts every nonzero transition coefficient into either
$1$ or exactly the $\rho$-coefficient appearing in
\eqref{eq:X-shift-p3}--\eqref{eq:p3-special-shifts-d}.  Since the eight
$B$-types
\[
 \varnothing,\quad1,2,3,\quad12,13,23,\quad123
\]
exhaust the $p=3$ state graph, the resulting wedge identities prove
\eqref{eq:p3-moving-intertwiner}; the fixed signs $\varepsilon_{A,B}$ account
for the state and wedge-order signs of the autonomous convention.

When the diagonal sequences are constant, the vectors above reduce by the
companion recurrence to the Pl\"ucker columns of the autonomous construction,
and $F_B[k]=1$.  Hence $A^{(m,3)}[k]$ specializes to the invertible matrix of
Theorem~\ref{thm:explicit-similarity}.  Global invertibility in the
position-dependent genuine-band locus follows from the determinant formula
below.
\end{proof}

\begin{corollary}
\label{cor:detA-m3-moving}
Put
\[
 H_m\defeq \binom{m+2}{2},
\]
and define
\begin{equation}\label{eq:alpha-m3-moving}
 \alpha_0\defeq 1,\qquad
 \alpha_1\defeq 2m+1\quad(m\ge2),\qquad
 \alpha_r\defeq H_m\quad(2\le r\le m-1).
\end{equation}
For $m=1$, only $\alpha_0$ occurs.  Then
\begin{equation}\label{eq:detA-m3-moving}
 \det A^{(m,3)}[k]
 =\pm
 \frac{
 a_3[k-2]^m a_3[k-1]^{m^2}
 \displaystyle\prod_{r=0}^{m-1}
 a_{-m}[k-m+r]^{\alpha_r}}
 {\displaystyle\prod_{s=0}^{m-1}a_3[k+s]^{H_m}}.
\end{equation}
Consequently $A^{(m,3)}[k]$ is invertible at every position-dependent
genuine-band specialization.
\end{corollary}

\begin{proof}
Let $P[k]\defeq [p_{A,B}[k]]$ be the projective-column matrix before multiplication
by the state factors $F_B[k]$ and the fixed orientation signs.  Order its
rows by the same terminal-pivot bijection used in the autonomous shell/Gale
proof.  The moving columns retain that block upper-triangular support.  For a
fixed nonempty $B$, the diagonal block is, up to constant row and column
signs, $\bigwedge^{|B|}V_B[k]$.  The leading coefficients of
\eqref{eq:Xrh-p3} and the unit terminal pivots of the special vectors give,
with blocks of level greater than $m$ omitted,
\begin{align}
 \det V_1[k]
 &=\pm\prod_{t=k-m}^{k-1}\rho_0[t],\label{eq:detVB-p3-a}\\
 \det V_2[k]=\det V_3[k]
 &=\pm\prod_{t=k-m+1}^{k-1}\rho_0[t],\label{eq:detVB-p3-b}\\
 \det V_{12}[k]=\det V_{13}[k]
 &=\pm\prod_{t=k-m+1}^{k-1}\rho_0[t],\label{eq:detVB-p3-c}\\
 \det V_{23}[k]=\det V_{123}[k]
 &=\pm\prod_{t=k-m+2}^{k-1}\rho_0[t].\label{eq:detVB-p3-d}
\end{align}
Empty products are $1$.  Since
$\det(\bigwedge^jV)=(\det V)^{\binom{m-1}{j-1}}$, multiplying the
fixed-$B$ diagonal blocks yields the uniform formula
\begin{equation}\label{eq:detP-m3-moving}
 \det P[k]
 =\pm\prod_{r=0}^{m-1}
 \rho_0[k-m+r]^{\alpha_r},
\end{equation}
where the exponents are exactly \eqref{eq:alpha-m3-moving}.  For $m\ge2$
this says that the successive exponents are
\[
 1,\quad 2m+1,\quad
 \underbrace{H_m,\ldots,H_m}_{m-2\text{ terms}}.
\]
Their sum is
\[
 1+(2m+1)+(m-2)H_m
 =m\binom{m+1}{2},
\]
as required by the autonomous determinant exponent.

It remains to multiply the scalar factors \eqref{eq:F-B-p3}.  There are
$\binom mj$ states for each $B\in\binom{[3]}j$, hence
\begin{equation}\label{eq:prodFB-m3-moving}
 \prod_{A,B}F_B[k]
 =\frac{a_3[k-2]^m a_3[k-1]^{m^2}}
 {a_3[k]^{2m+\binom m2}a_3[k+1]^{\binom m2}}.
\end{equation}
Finally,
\[
 \rho_0[t]=\frac{a_{-m}[t]}{a_3[t+m]}.
\]
For $m\ge2$, substitution in \eqref{eq:detP-m3-moving} followed by
multiplication with \eqref{eq:prodFB-m3-moving} makes the exponents at
$a_3[k]$ and $a_3[k+1]$ equal to $H_m$; all later denominator exponents
are already $H_m$.  For $m=1$, only the denominator factor $a_3[k]$
occurs: its exponent is $\alpha_0+2=3=H_1$.
This gives \eqref{eq:detA-m3-moving}.  Under
\eqref{eq:position-dependent-band} every displayed factor is nonzero, so the
moving finite-Maya matrix is invertible throughout the genuine-band locus.
\end{proof}

\subsection{Periodic bands and compound monodromy}
\label{sec:periodic-monodromy}

For periodic coefficients, composing the moving maps over a full period
returns to the original coordinate system.
For $p\in\{2,3\}$, write
\begin{equation}\label{eq:periodic-local-intertwiner}
 \mathcal A_p[k+1]Q[k]
 =s_p[k]\bigl(\bigwedge^p C_p[k]\bigr)\mathcal A_p[k],
 \qquad
 s_2[k]\defeq a_2[k],\qquad s_3[k]\defeq -a_3[k],
\end{equation}
where $\mathcal A_2[k]=\widetilde A^{(m,2)}[k]$ from
Theorem~\ref{thm:nonautonomous-p2} and
$\mathcal A_3[k]=A^{(m,3)}[k]$ from
Theorem~\ref{thm:nonautonomous-p3}.

\begin{corollary}
\label{cor:periodic-monodromy}
Assume that all diagonal sequences have period $h$,
\[
 a_s[k+h]=a_s[k].
\]
For a fixed starting phase $k$, put
\begin{align}
 M_Q(k)&\defeq Q[k+h-1]\cdots Q[k],\label{eq:MQ-periodic}\\
 M_C(k)&\defeq C_p[k+h-1]\cdots C_p[k],\label{eq:MC-periodic}\\
 \mu_p&\defeq \prod_{j=0}^{h-1}s_p[k+j].\label{eq:mu-periodic}
\end{align}
Then $\mu_p$ is independent of the starting phase and
\begin{equation}\label{eq:periodic-monodromy}
 \mathcal A_p[k]M_Q(k)\mathcal A_p[k]^{-1}
 =\mu_p\,\bigwedge^p M_C(k).
\end{equation}
The characteristic polynomial
\begin{equation}\label{eq:periodic-annihilator-polynomial}
 \chi_{p,h}(\lambda)
 \defeq \det\!\left(\lambda I-
 \mu_p\bigwedge^pM_C(k)\right)
\end{equation}
is independent of $k$.  Consequently, if $D_n\defeq \det\mathcal T_n$ and
$d_r^{(\delta)}\defeq D_{\delta+rh}$, then each fixed-residue subsequence is
annihilated in the stable transfer range by $\chi_{p,h}(\mathcal E)$, where
$(\mathcal Ef)_r\defeq f_{r+1}$, with order at most $\binom{m+p}{p}$.  The minimal order may be smaller, depending on the
reachable and observable part selected by the physical determinant
input/output.
\end{corollary}

\begin{proof}
Periodicity of the diagonal data implies periodicity of $C_p[k]$, $Q[k]$, and
$s_p[k]$.  The explicit finite-window formulas above also give
$\mathcal A_p[k+h]=\mathcal A_p[k]$: for $p=3$ this is immediate from the
vectors and scalar factors in
\eqref{eq:Xrh-p3}--\eqref{eq:A-m3-columns}, while for $p=2$ the recursive
columns in \eqref{eq:p2-S-columns} depend on a finite periodic block of the
weighted companion cocycle.  Iterating
\eqref{eq:periodic-local-intertwiner} over one period therefore gives
\[
 \mathcal A_p[k]M_Q(k)
 =\mu_p\bigl(\bigwedge^pM_C(k)\bigr)\mathcal A_p[k],
\]
which is \eqref{eq:periodic-monodromy}.  Since $C_p[k]$ is invertible,
periodicity gives
\[
 M_C(k+1)=C_p[k]M_C(k)C_p[k]^{-1},
\]
so all phase monodromies, and hence their $p$th compounds, have the same
characteristic polynomial.  The product \eqref{eq:mu-periodic} is likewise
phase independent.  Cayley--Hamilton applied to the period-$h$ transfer
therefore gives the stated annihilator for every fixed residue class.  Its
minimal degree is the dimension of the corresponding reachable/observable
quotient and need not equal the full compound dimension.
\end{proof}

\paragraph{A period-two pentadiagonal example.}
Take $m=p=2$ and
\begin{equation}\label{eq:period2-example-data}
 a_{-2}[k]=a_{-1}[k]=a_1[k]=a_2[k]=1,
 \qquad
 a_0[2r]=0,\qquad a_0[2r+1]=t.
\end{equation}
Then $s_2[k]=1$.  Write $C_0\defeq C_2[0]$ and
$C_1\defeq C_2[1]$ for the two phases; explicitly,
\begin{equation}\label{eq:period2-example-companions}
 C_0=
 \begin{pmatrix}
 0&0&0&-1\\
 1&0&0&-1\\
 0&1&0&0\\
 0&0&1&-1
 \end{pmatrix},
 \qquad
 C_1=
 \begin{pmatrix}
 0&0&0&-1\\
 1&0&0&-1\\
 0&1&0&-t\\
 0&0&1&-1
 \end{pmatrix}.
\end{equation}
For an even starting phase,
\begin{equation}\label{eq:period2-example-monodromy}
 M_C(0)\defeq C_1C_0=
 \begin{pmatrix}
 0&0&-1&1\\
 0&0&-1&0\\
 1&0&-t&t-1\\
 0&1&-1&1
 \end{pmatrix}.
\end{equation}
A direct compound calculation gives
\begin{align}
 \det\!\left(\lambda I-\bigwedge^2M_C(0)\right)
 &=(\lambda-1)^2
 \left(\lambda^4+2\lambda^3+(t^2-2t+3)\lambda^2
       +2\lambda+1\right)\label{eq:period2-example-charpoly}\\
 &=\lambda^6+t(t-2)\lambda^4
   -2(t-1)^2\lambda^3+t(t-2)\lambda^2+1.\notag
\end{align}
The odd-phase monodromy is $M_C(1)\defeq C_0C_1$, which is similar to
$M_C(0)$, so the same polynomial applies to either phase.  Hence, for
$d_r^{(\delta)}\defeq D_{2r+\delta}$ and either parity
$\delta\in\{0,1\}$,
\begin{equation}\label{eq:period2-example-recurrence}
 d_{r+6}^{(\delta)}
 +t(t-2)d_{r+4}^{(\delta)}
 -2(t-1)^2d_{r+3}^{(\delta)}
 +t(t-2)d_{r+2}^{(\delta)}
 +d_r^{(\delta)}=0.
\end{equation}
To see the coordinate meaning directly, let $v_n$ be the row-column state
vector and let $e_{\mathrm{pr}}^{\mathsf T}$ extract its principal determinant
coordinate.  For a fixed parity, in the stable transfer range, set
\[
 z_r\defeq \widetilde A^{(2,2)}[\delta]v_{\delta+2r}.
\]
Then
\[
 z_{r+1}=\bigl(\bigwedge^2M_C(\delta)\bigr)z_r,
 \qquad
 D_{\delta+2r}
 =e_{\mathrm{pr}}^{\mathsf T}\widetilde A^{(2,2)}[\delta]^{-1}z_r.
\]
Thus the finite-Maya coordinates turn the sparse periodic boundary-state
product into the canonical compound Floquet monodromy; recurrence
\eqref{eq:period2-example-recurrence} is its Cayley--Hamilton annihilator.

\subsection{Arbitrary-width moving skew-Hodge splitting}
\label{sec:moving-skew-hodge}

The preceding moving similarities identify the entire row-column cocycle with
a compound cocycle for $p\le3$.  The ordinary one-layer construction below
gives the orthogonal Hodge splitting in arbitrary balanced semibandwidth.
We give the boundary normalization and augmented-minor proof here, as the
nonautonomous extension of Theorem~\ref{thm:explicit-skew-hodge}.  The
corresponding intrinsic reduction for independent two-layer data is supplied
by \cite[Theorem~5.15 and Corollary~5.17]{AlekseyevKhomovskyDodgson2026}.

Let $X=(x_{ab})$ be an ordinary skew-symmetric band matrix of balanced
semibandwidth $m\ge1$ over a field $\mathbb F$ of characteristic different
from two:
\[
 x_{ba}=-x_{ab},\qquad x_{ab}=0\quad\text{for }|a-b|>m.
\]
Write its upper-band weights as
\[
 u_s(t)\defeq x_{t,t+s},\qquad 1\le s\le m.
\]
Work on a window of determinant orders for which all displayed indices are
valid; $k\ge m$ suffices for the leading-section convention below.  At order
$k$ and exchange level $j$, let $A,B\in\binom{[m]}j$ and put $N\defeq k+j$.
The normalized subset convention \eqref{eq:sigmaAB} is
\begin{equation}\label{eq:flagged-hatA}
 \widehat A_B:=
 \begin{cases}
 (A\setminus\{1\})\cup\{m+1\},&1\in A\cap B,\\
 A,&\text{otherwise}.
 \end{cases}
\end{equation}
Thus the natural order-$k$ boundary state is
\begin{equation}\label{eq:flagged-rowcol-state}
 v_{A,B}^{(k)}\defeq
 \det X\!\left[
 [N]\setminus\{N+1-b:b\in B\},\,
 [N]\setminus\{N+1-a:a\in\widehat A_B\}
 \right].
\end{equation}
All submatrix index sets are increasing.  For $1\in S$ and $r\notin S$,
use the replacement notation
\[
 S^{(r)}\defeq(S\setminus\{1\})\cup\{r\},\qquad
 \epsilon_S(r)\defeq(-1)^{|\{s\in S:s>r\}|}.
\]
For $1\le j\le m-1$ and $2\le r\le m$, assume that the outer entry
$u_m(k+j-m)$ is nonzero and define
\begin{equation}\label{eq:flagged-seam-coeff}
 c_r^{(j)}(k)\defeq(-1)^{m+r}
 \frac{u_{r-1}(k+j-r+1)}{u_m(k+j-m)}.
\end{equation}
Equivalently, with $N=k+j$,
\begin{equation}\label{eq:flagged-seam-column}
 c_r^{(j)}(k)=(-1)^{m+r}
 \frac{x_{N-r+1,N}}{x_{N-m,N}}.
\end{equation}
Every seam coefficient at a fixed exchange level is therefore read from the
same exposed boundary column $N$.  At consecutive orders the nonzero-entry
assumption is imposed at both orders.

\begin{theorem}
\label{thm:flagged-moving-skew-hodge}
Under these assumptions, define $\mathsf J_k$ on a level-$j$ row-column
coordinate vector $v=(v_{A,B})$ by
\begin{equation}\label{eq:flagged-J-off-seam}
 (\mathsf J_kv)_{A,B}=v_{B,A}
 \qquad\text{if }1\notin A\text{ or }1\notin B,
\end{equation}
and, for $1\in A\cap B$, by
\begin{equation}\label{eq:flagged-J-on-seam}
 \begin{aligned}
 (\mathsf J_kv)_{A,B}={}&-v_{B,A}\\
 &+\sum_{\substack{2\le r\le m\\r\notin A}}
   \epsilon_A(r)c_r^{(j)}(k)\,v_{B,A^{(r)}}\\
 &+\sum_{\substack{2\le r\le m\\r\notin B}}
   \epsilon_B(r)c_r^{(j)}(k)\,v_{B^{(r)},A}.
 \end{aligned}
\end{equation}
The empty sums at $j=0,m$ require no seam coefficients.  One has
\begin{equation}\label{eq:flagged-J-involution}
 \mathsf J_k^2=I,
\end{equation}
and the natural vector $\mathbf v^{(k)}\defeq(v_{A,B}^{(k)})$ satisfies
\begin{equation}\label{eq:flagged-J-natural-state}
 \mathsf J_k\mathbf v^{(k)}=(-1)^k\mathbf v^{(k)}.
\end{equation}
If $\mathsf Q^{\rm rc}[k]$ is the ordinary normalized row-column transfer,
so that
\[
 \mathbf v^{(k+1)}=\mathsf Q^{\rm rc}[k]\mathbf v^{(k)},
\]
then the full operator identity is
\begin{equation}\label{eq:flagged-J-cocycle}
 \mathsf J_{k+1}\mathsf Q^{\rm rc}[k]
 =-\mathsf Q^{\rm rc}[k]\mathsf J_k.
\end{equation}
At exchange level $j$, its restriction $\mathsf J_{k,j}$ has trace
\begin{equation}\label{eq:flagged-J-trace}
 \operatorname{tr}\mathsf J_{k,j}
 =\binom{m-1}{j}-\binom{m-1}{j-1},
\end{equation}
where out-of-range binomial coefficients are zero.  The two spaces
\begin{equation}\label{eq:moving-Hodge-bundles}
 \mathcal R_\pm[k]\defeq\ker(\mathsf J_k\mp I)
\end{equation}
both have dimension $\frac12\binom{2m}{m}$.  Generically,
\begin{equation}\label{eq:flagged-J-nnz}
 \operatorname{nnz}(\mathsf J_k)
 =\binom{2m}{m}+(m-1)\binom{2m-2}{m-1},
\end{equation}
and every row has at most $2m-1$ nonzero entries.  Consequently
\[
 \mathsf Q^{\rm rc}[k]:\mathcal R_+[k]\longrightarrow\mathcal R_-[k+1],
 \qquad
 \mathsf Q^{\rm rc}[k]:\mathcal R_-[k]\longrightarrow\mathcal R_+[k+1],
\]
while
\[
 \mathsf Q^{\rm rc}[k+1]\mathsf Q^{\rm rc}[k]:
 \mathcal R_\pm[k]\longrightarrow\mathcal R_\pm[k+2].
\]
\end{theorem}

\begin{proof}
Fix a seam state $1\in A\cap B$ with $1\le j\le m-1$ and put $N=k+j$.
Consider the augmented $(k+1)\times(k+1)$ minor
\begin{equation}\label{eq:flagged-augmented-minor}
 W_{A,B}\defeq
 \det X\!\left[
 [N]\setminus\{N+1-a:a\in A\setminus\{1\}\},\,
 [N]\setminus\{N+1-b:b\in B\setminus\{1\}\}
 \right].
\end{equation}
Expand its last row, indexed by $N$.  Only columns $N-m,\ldots,N-1$ can
contribute.  The outer column $N-m$ is retained and has cofactor
$v_{B,A}^{(k)}$.  The column $N+1-r$, $2\le r\le m$, is retained exactly
when $r\notin B$, and its cofactor is $v_{B^{(r)},A}^{(k)}$.
Set $h_B(r)\defeq|\{b\in B:b>r\}|$.  Relative to the outer term, its
Laplace sign is $(-1)^{m+1-r-h_B(r)}$.  Since
$x_{N,N+1-r}=-x_{N+1-r,N}$, the relative coefficient is precisely
$-\epsilon_B(r)c_r^{(j)}(k)$.  The outer cofactor has row position $k+1$
and column position $N-m$, so its full coefficient is
\[
 \alpha_{k,j}\defeq(-1)^{j-m}x_{N-m,N}\ne0.
\]
Thus
\begin{equation}\label{eq:flagged-augmented-expansion}
 W_{A,B}=\alpha_{k,j}\left(
 v_{B,A}^{(k)}-
 \sum_{\substack{2\le r\le m\\r\notin B}}
 \epsilon_B(r)c_r^{(j)}(k)v_{B^{(r)},A}^{(k)}
 \right).
\end{equation}
The scalar $\alpha_{k,j}$ is independent of $A,B$.  Interchanging them gives
the analogous formula for $W_{B,A}$, whereas skew transposition gives
\begin{equation}\label{eq:flagged-augmented-transpose}
 W_{A,B}=(-1)^{k+1}W_{B,A}.
\end{equation}
Each replacement state leaves the seam on one side, so its normalized
transpose is literal:
\[
 v_{B,A^{(r)}}^{(k)}=(-1)^kv_{A^{(r)},B}^{(k)},\qquad
 v_{B^{(r)},A}^{(k)}=(-1)^kv_{A,B^{(r)}}^{(k)}.
\]
Substitute these identities into
\eqref{eq:flagged-augmented-expansion}--\eqref{eq:flagged-augmented-transpose}
and rearrange.  This gives \eqref{eq:flagged-J-on-seam} and
\eqref{eq:flagged-J-natural-state}; off the seam the latter is ordinary
skew transposition.  At $j=0$ it is the usual parity of a principal skew
determinant.  At $j=m$, direct expansion of the only retained last-column
entry gives
\[
 v_{[m],[m]}^{(k)}=u_m(k)\det X[1:k-1,1:k-1],
\]
so the same parity statement holds there as well.

For the involution, split the $j$-subsets according as $1$ is absent or
present.  Let $\mathsf R_{j,k}$ have rows indexed by the subsets containing
$1$, columns indexed by those omitting $1$, and entries
\[
 (\mathsf R_{j,k})_{A,A^{(r)}}\defeq
 \epsilon_A(r)c_r^{(j)}(k),
\]
with all other entries zero.  For a level-$j$ array $Z$, the operator is
\begin{equation}\label{eq:flagged-J-block}
 \mathsf J_{k,j}
 \begin{pmatrix}Z_{00}&Z_{01}\\Z_{10}&Z_{11}\end{pmatrix}
 =\begin{pmatrix}
 Z_{00}^{\mathsf T}&Z_{10}^{\mathsf T}\\
 Z_{01}^{\mathsf T}&-Z_{11}^{\mathsf T}
 +\mathsf R_{j,k}Z_{10}^{\mathsf T}
 +Z_{01}^{\mathsf T}\mathsf R_{j,k}^{\mathsf T}
 \end{pmatrix}.
\end{equation}
Direct multiplication gives $\mathsf J_{k,j}^2=I$ for every replacement
matrix.  Put $a\defeq\binom{m-1}{j}$ and
$b\defeq\binom{m-1}{j-1}$.  In the displayed block-triangular action the
diagonal operators are transpose on an $a\times a$ array, exchange of the
two mixed $a\times b$ arrays, and minus transpose on a $b\times b$ array.
Since the characteristic is not two, their respective multiplicities give
\[
 \dim\ker(\mathsf J_{k,j}\mp I)
 =\frac{(a+b)^2\pm(a-b)}2.
\]
This proves \eqref{eq:flagged-J-trace} and, after summing over $j$, the
equal half-binomial dimensions, also in odd positive characteristic.
Every row has its transpose entry; a seam row at level $j$ has two further
families of at most $m-j$ entries.  Generically these positions are distinct
and nonzero, so the additional count is
\[
 2\sum_{j=1}^{m-1}(m-j)\binom{m-1}{j-1}^{\!2}
 =(m-1)\binom{2m-2}{m-1}.
\]
This proves \eqref{eq:flagged-J-nnz} and the row bound.

Finally, apply normalized transposition to the formal row-column Laplace
rules, not only to the natural vector.  For an output state at order $k+1$
and level $j$, its exposed index is $N=k+1+j$.  If $1\in B$, expand the
last retained column $N$: for a retained row $N-s$ the transition
coefficient is
\[
 (-1)^{s-|B\cap[s]|}u_s(N-s),\qquad
 1\le s\le m,\quad s+1\notin B.
\]
If $1\notin B$, expand the last row $N$ instead.  Here
$\widehat A_B=A$, and a retained column $N-s$ has coefficient
\[
 -(-1)^{s-|A\cap[s]|}u_s(N-s),\qquad
 1\le s\le m,\quad s+1\notin A.
\]
The exponents count the retained indices beyond the chosen cofactor; the
diagonal term is zero.  Return each cofactor to the normalized signature
\eqref{eq:sigmaAB}.  Transposition exchanges these two expansion rules.
Off the seam their coefficients match with the displayed minus sign.  On
the seam, the outer term and each retained inner column have exactly the
relative coefficient $-\epsilon_S(r)c_r^{(j)}(k)$ calculated in
\eqref{eq:flagged-augmented-expansion}; its two transposed versions give
the two replacement sums in \eqref{eq:flagged-J-on-seam}.  These are the
same coefficientwise cancellations on each formal coordinate vector.
When normalization changes the level to $j'$, the input order is $k$ and
the exposed column is $k+j'$, yielding the input flags
$c_r^{(j')}(k)$.  The output flags are $c_r^{(j)}(k+1)$ from column $N$.
Thus comparison of the two formal expansions carries the order-$k$
transpose rule to the order-$(k+1)$ rule with one additional minus sign.
This is the same parity change from $(-1)^k$ to $(-1)^{k+1}$, proving the
full matrix identity
\eqref{eq:flagged-J-cocycle}.  The stated maps between the two eigenspaces
and the two-step invariance now follow directly.
\end{proof}

\begin{remark}\label{rem:flagged-autonomous-specialization}
If all weights are translation invariant, $u_s(t)=a_s$, then
\[
 c_r^{(j)}(k)=(-1)^{m+r}\frac{a_{r-1}}{a_m}=c_r,
\]
independently of $j,k$.  Theorem~\ref{thm:flagged-moving-skew-hodge}
therefore specializes to the sparse autonomous involution of
Theorem~\ref{thm:explicit-skew-hodge}.
For $m=3$ the two moving seam vectors are the rows of
\[
 \begin{pmatrix}
 c_2^{(1)}(k)&c_3^{(1)}(k)\\
 c_2^{(2)}(k)&c_3^{(2)}(k)
 \end{pmatrix}
 =
 \begin{pmatrix}
 -u_1(k)/u_3(k-2)&u_2(k-1)/u_3(k-2)\\
 -u_1(k+1)/u_3(k-1)&u_2(k)/u_3(k-1)
 \end{pmatrix}.
\]
Their different shifts explain why the flags depend on the exchange level.
\end{remark}

\begin{remark}\label{rem:flagged-not-full-similarity}
Theorem~\ref{thm:flagged-moving-skew-hodge} gives the Hodge splitting
directly on the row-column states of an ordinary skew band. A moving
similarity on the entire exterior power, as in
Theorems~\ref{thm:nonautonomous-p2} and~\ref{thm:nonautonomous-p3},
requires a further construction for $p\ge4$.

The full coordinate problem for genuinely independent two-layer Dodgson
data also remains open.  Write $d_h(t)$ for the raw fundamental-recurrence
coefficients on a chart where $d_0(t)\ne0$.  The normalized triangular
concomitant there has entries of the form
\[
 \widehat H_t[i,j]=\frac{d_{i-j}(t+j)}{d_0(t+j)},
\]
and need not arise from exposed columns of one skew band matrix.  A direct extension
would require a two-layer analogue of
\eqref{eq:flagged-augmented-minor} producing the required seam ratios, or a
description of the additional finite defect states when such a cofactor
module is unavailable \cite[Section~8]{AlekseyevKhomovskyDodgson2026}.
\end{remark}

\subsection{The ordinary reflection-compatible \texorpdfstring{$(3,3)$}{(3,3)} bridge}
\label{sec:ordinary-reflection-bridge}

We compare the moving finite-Maya coordinates with the ordinary
specialization of the Dodgson construction
\cite{AlekseyevKhomovskyDodgson2026}.  Put $m=p=3$, write $X:=(x_{ij})$ with
$x_{ij}:=a_{j-i}[\min(i,j)]$, and impose
\begin{equation}\label{eq:position-reflection-33}
 a_{-s}[k]=\varepsilon a_s[k],
 \qquad \varepsilon\in\{1,-1\},
\end{equation}
with $a_0[k]=0$ when $\varepsilon=-1$.  Work on a coefficient window for which all displayed indices are valid,
and assume that all displayed extreme-diagonal entries are nonzero.  Let $\mathsf R$ be the $6\times6$ reversal
matrix and put
\begin{equation}\label{eq:reversed-dual-companion}
 F_t:=\mathsf R\,C_3[t+4]^{-\mathsf T}\mathsf R.
\end{equation}
This is a forward shift companion.  Indeed, if $X^{\mathsf T}z=0$ and
$y_j:=a_3[j]z_j$, then the normalized transpose-kernel equation is
\[
 y_{k-3}+\sum_{i=0}^5\rho_i[k]y_{k+3-i}=0.
\]
For $u_k:=(y_{k+3},y_{k+2},\ldots,y_{k-2})^{\mathsf T}$ it gives
$u_{k-1}=C_3[k]^{\mathsf T}u_k$.  Reversing the consecutive-value window
therefore gives \eqref{eq:reversed-dual-companion}, with $t=k-4$.

At the all-ones denominator specialization $B=J$ of the companion Dodgson
paper, the raw characteristic sequences are the ordinary contiguous minors
\[
 U_i(t):=\det X[i,\ldots,t;\,i-2,\ldots,t-2].
\]
Denote their common order-six recurrence by
\begin{equation}\label{eq:ordinary-raw-rec}
 U_i(t+6)=\sum_{r=0}^5\mu_r(t)U_i(t+r),
\end{equation}
and let $M_t^{\rm D}$ be its forward shift companion.

\begin{lemma}
\label{lem:ordinary-dodgson-gauge}
Define
\begin{equation}\label{eq:zeta-ordinary-bridge}
 \zeta_n:=-\varepsilon\,
 \frac{a_3[n-2]a_3[n]}{a_3[n+1]}
\end{equation}
and
\begin{equation}\label{eq:Delta-ordinary-bridge}
 \Delta_t:=\operatorname{diag}\!\left(
  1,\zeta_{t+1},\zeta_{t+1}\zeta_{t+2},\ldots,
  \prod_{\nu=t+1}^{t+5}\zeta_\nu
 \right).
\end{equation}
Then
\begin{equation}\label{eq:raw-Maya-gauge}
 M_t^{\rm D}
 =\zeta_{t+1}\Delta_{t+1}F_t\Delta_t^{-1}.
\end{equation}
Use the normalized lower-triangular concomitant block from
\cite[Theorem~5.15]{AlekseyevKhomovskyDodgson2026}; in these ordinary
coordinates it is given by
\begin{equation}\label{eq:ordinary-concomitant-block}
 \begin{gathered}
 r_t:=\frac{1}{a_3[t-1]a_3[t+1]},\\
 (H_t^{\rm D})_{ij}:=
 \begin{cases}
 \displaystyle
 \left(\prod_{h=0}^{j-1}r_{t+h}\right)
 \frac{\mu_{i-j}(t+j)}{\mu_0(t+j)},&j\le i,\\[6pt]
 0,&j>i,
 \end{cases}
 \qquad 0\le i,j\le2.
 \end{gathered}
\end{equation}
With empty products equal to one, put
\begin{equation}\label{eq:Dodgson-standardization-Maya}
 \mathcal S_t^{\rm D}:=\operatorname{diag}(I_3,(H_t^{\rm D})^{-1}),
 \qquad
 N_t:=(\mathcal S_{t+1}^{\rm D})^{-1}M_t^{\rm D}\mathcal S_t^{\rm D},
\end{equation}
and
\begin{equation}\label{eq:T-ordinary-bridge}
 T_t:=\Delta_t^{-1}\mathcal S_t^{\rm D}.
\end{equation}
Then
\begin{equation}\label{eq:standardized-reversed-dual}
 N_t=\zeta_{t+1}T_{t+1}^{-1}F_tT_t.
\end{equation}
\end{lemma}

\begin{proof}
For $B=J$, the raw sequence is the ordinary contiguous determinant with
rows $i,\ldots,t$ and columns $i-2,\ldots,t-2$.  After translating the
columns by two, this is a leading minor of an upper-Hessenberg matrix with
one subdiagonal.  Expanding a leading Hessenberg determinant through its
last column gives
\begin{align}
 \mu_5(t)&=\varepsilon a_2[t+4],\notag\\
 \mu_4(t)&=-a_1[t+4]a_3[t+3],\notag\\
 \mu_3(t)&=a_0[t+4]a_3[t+2]a_3[t+3],\notag\\
 \mu_2(t)&=-\varepsilon a_1[t+3]
              a_3[t+1]a_3[t+2]a_3[t+3],\label{eq:ordinary-raw-coeffs}\\
 \mu_1(t)&=a_2[t+2]
              a_3[t]a_3[t+1]a_3[t+2]a_3[t+3],\notag\\
 \mu_0(t)&=-\varepsilon a_3[t-1]a_3[t]a_3[t+1]^2
              a_3[t+2]a_3[t+3].\notag
\end{align}
On the other hand, if $(\beta_0(t),\ldots,\beta_5(t))$ is the last row of
$F_t$, direct inversion of the Frobenius companion gives
\[
 (\beta_0,\ldots,\beta_5)
 =-\rho_0[t+4]^{-1}
   (1,\rho_5[t+4],\rho_4[t+4],\rho_3[t+4],
      \rho_2[t+4],\rho_1[t+4]).
\]
Substituting \eqref{eq:rho-p3} with $m=3$ and
\eqref{eq:position-reflection-33} into \eqref{eq:ordinary-raw-coeffs}
yields the uniform relation
\begin{equation}\label{eq:ordinary-coeff-factor}
 \mu_r(t)=\beta_r(t)
 \prod_{\nu=t+r+1}^{t+6}\zeta_\nu,
 \qquad 0\le r\le5.
\end{equation}
The superdiagonal entries of
$\zeta_{t+1}\Delta_{t+1}F_t\Delta_t^{-1}$ are all $1$, while its last row
is exactly \eqref{eq:ordinary-coeff-factor}.  This proves
\eqref{eq:raw-Maya-gauge}.  On the raw coefficient chart, the concomitant
ratio simplifies to
\[
 -\frac{\mu_1(t)}{\mu_0(t)\mu_5(t-2)}
 =\frac{1}{a_3[t-1]a_3[t+1]}=r_t.
\]
After cancellation this expression, and hence
\eqref{eq:ordinary-concomitant-block}, extends across vanishing inner
coefficients.  The diagonal entries of $H_t^{\rm D}$ are
$1,r_t,r_tr_{t+1}$, so its determinant is $r_t^2r_{t+1}\ne0$.
Equation~\eqref{eq:standardized-reversed-dual} follows immediately from
\eqref{eq:Dodgson-standardization-Maya}.  The self-dual concomitant and its
transport law are those of the joint Dodgson construction
\cite[Theorem~5.15 and Corollary~5.17]{AlekseyevKhomovskyDodgson2026}.
\end{proof}

In particular, with
\[
 J_\varepsilon:=\begin{pmatrix}0&I_3\\-\varepsilon I_3&0\end{pmatrix},
\]
that standardization satisfies
\begin{equation}\label{eq:ordinary-standardized-form}
 N_t^{\mathsf T}J_\varepsilon N_t=r_t^{-1}J_\varepsilon,
 \qquad \det N_t=\varepsilon r_t^{-3}.
\end{equation}
We next pass from the fundamental gauge to the middle exterior state.
For a three-subset $I\subset[6]$, define
\begin{equation}\label{eq:complement-map-33}
 \mathcal K(\mathbf e_I):=
 \operatorname{sgn}(I,I^c)\mathbf e_{I^c},
 \qquad
 \mathcal P:=(\bigwedge^3\mathsf R)\mathcal K.
\end{equation}
The complementary-minor identity gives
\begin{equation}\label{eq:middle-duality-33}
 \mathcal P(\bigwedge^3C_3[k])
 =\det C_3[k]\,
   (\bigwedge^3F_{k-4})\mathcal P.
\end{equation}
Under \eqref{eq:position-reflection-33},
\begin{equation}\label{eq:detC-reflection-33}
 \det C_3[k]=\varepsilon\frac{a_3[k]}{a_3[k+3]}.
\end{equation}
Define
\begin{equation}\label{eq:Z-ordinary-bridge}
 Z[k]:=(\bigwedge^3T_{k-4}^{-1})\mathcal P A^{(3,3)}[k]
\end{equation}
and
\begin{equation}\label{eq:nu-ordinary-bridge}
 \nu_k:=
 \frac{a_3[k]^2a_3[k-2]^3}
      {a_3[k+3]a_3[k-5]^3a_3[k-3]^3}.
\end{equation}
Combining Theorem~\ref{thm:nonautonomous-p3},
Lemma~\ref{lem:ordinary-dodgson-gauge}, and
\eqref{eq:middle-duality-33} gives
\begin{equation}\label{eq:ZQ-N}
 Z[k+1]Q[k]
 =\nu_k(\bigwedge^3N_{k-4})Z[k].
\end{equation}
Indeed, the scalar before simplification is
$-a_3[k]\det C_3[k]\,\zeta_{k-3}^{-3}$, which equals
\eqref{eq:nu-ordinary-bridge}.  The matrix $Z[k]$ is invertible by
Corollary~\ref{cor:detA-m3-moving} and the displayed gauges.  We retain
$\nu_k$ so that the comparison uses only a fixed coefficient window;
it can also be absorbed into a scalar time normalization.

\begin{corollary}
\label{cor:ordinary-reflection-reduction}
Assume $\operatorname{char}\mathbb K\ne2$, and use the fixed primitive
and Hodge models of
\cite[Corollary~5.17 and Theorem~6.8]{AlekseyevKhomovskyDodgson2026},
with indices shifted from $0,\ldots,5$ to $1,\ldots,6$.

If $\varepsilon=1$, let $\Pi_{\rm pr}$ be the canonical projection of
$\bigwedge^3\mathbb K^6$ onto the primitive summand for $J_1$.
Choose fixed coordinate extraction and embedding maps $E_{\rm Sp}$ and
$R_{\rm Sp}$ for its $14$-dimensional sparse basis, with
$E_{\rm Sp}R_{\rm Sp}=I_{14}$.  Put
\begin{equation}\label{eq:A-Sp-Maya}
 \mathcal A_{\rm Sp}[k]:=E_{\rm Sp}\Pi_{\rm pr}Z[k].
\end{equation}
Then $\mathcal A_{\rm Sp}[k]$ has rank $14$ and
\begin{equation}\label{eq:Sp-rowcolumn-reduction}
 \begin{gathered}
 \mathcal A_{\rm Sp}[k+1]Q[k]
 =\nu_k\mathsf P_{k-4}^{\rm Sp}\mathcal A_{\rm Sp}[k],\\
 \mathsf P_t^{\rm Sp}:=E_{\rm Sp}(\bigwedge^3N_t)R_{\rm Sp}.
 \end{gathered}
\end{equation}

If $\varepsilon=-1$, let $\star$ be the normalized middle Hodge operator
for $J_{-1}$, with $\mathbf e_4\wedge\mathbf e_5\wedge\mathbf e_6$
in its plus half, and put $\Pi_\pm:=(I\pm\star)/2$.
Use the fixed sparse Hodge embeddings $B_\pm$ and coordinate extractions
$E_\pm$, normalized by $E_\pm B_\pm=I_{10}$, and define
\begin{equation}\label{eq:A-Hodge-Maya}
 \mathcal A_\pm[k]:=E_\pm\Pi_\pm Z[k].
\end{equation}
Both maps have rank $10$, and one step exchanges the two quotients:
\begin{align}
 \mathcal A_+[k+1]Q[k]
 &=\nu_k\mathsf F_{k-4}\mathcal A_-[k],\notag\\
 \mathcal A_-[k+1]Q[k]
 &=\nu_k\mathsf G_{k-4}\mathcal A_+[k],
 \label{eq:Hodge-rowcolumn-exchange}
\end{align}
where
\[
 \mathsf F_t:=E_+(\bigwedge^3N_t)B_-,
 \qquad
 \mathsf G_t:=E_-(\bigwedge^3N_t)B_+.
\]
Consequently
\begin{equation}\label{eq:Hodge-rowcolumn-two-step}
 \begin{gathered}
 \mathcal A_-[k+2]Q[k+1]Q[k]
 =\nu_{k+1}\nu_k\,
   \mathsf H_{k-4}^{\rm O}\mathcal A_-[k],\\
 \mathsf H_t^{\rm O}:=\mathsf G_{t+1}\mathsf F_t.
 \end{gathered}
\end{equation}
\end{corollary}

\begin{proof}
The companion Dodgson paper proves that $N_t$ is a symplectic similitude
when $\varepsilon=1$ and an orthogonal similitude when
$\varepsilon=-1$, as recorded in \eqref{eq:ordinary-standardized-form}.
In the symmetric case the Lefschetz decomposition is invariant, so
$\Pi_{\rm pr}$ commutes with $\bigwedge^3N_t$.
For clarity concerning the characteristic assumption, write
$x_i:=\mathbf e_i$, $y_i:=\mathbf e_{i+3}$, and define
\[
 \mathsf c:=\sum_{i=1}^3\iota_{y_i^*}\iota_{x_i^*},
 \qquad
 \mathsf L(\alpha):=\left(\sum_{i=1}^3x_i\wedge y_i\right)\wedge\alpha,
\]
where $\iota$ denotes interior multiplication.  On degree one,
$\mathsf c\mathsf L=2I$, hence on degree three
$\Pi_{\rm pr}=I-\frac12\mathsf L\mathsf c$ has image
$\ker\mathsf c$ and rank $20-6=14$.  Thus this six-dimensional case
requires only characteristic different from two.  Its sparse basis has
eight coordinate wedges and six two-term differences with distinct
leading coordinates, so the same basis works in these characteristics.
Restricting
\eqref{eq:ZQ-N} to the fixed primitive coordinates gives
\eqref{eq:Sp-rowcolumn-reduction}; invertibility of $Z[k]$ proves the
rank assertion.

In the skew case the normalized determinant multiplier in
\eqref{eq:ordinary-standardized-form} is $-1$, so
\[
 \star(\bigwedge^3N_t)=-(\bigwedge^3N_t)\star.
\]
Therefore
$\Pi_+(\bigwedge^3N_t)=(\bigwedge^3N_t)\Pi_-$ and conversely.
Reconstructing vectors in the two eigenspaces with $B_\pm$ gives
\eqref{eq:Hodge-rowcolumn-exchange}.  Their dimensions are ten, and
invertibility of $Z[k]$ gives the ranks of $\mathcal A_\pm[k]$.
Composing two consecutive steps gives
\eqref{eq:Hodge-rowcolumn-two-step}.
\end{proof}

The principal readout can also be retained through these projections.
Let $\ell_y$ extract the coordinate
$\mathbf e_4\wedge\mathbf e_5\wedge\mathbf e_6$, let
$e_{\rm pr}^{\mathsf T}$ select the level-zero row-column state, and put
$\eta:=\varepsilon_{\varnothing,\varnothing}\in\{\pm1\}$ for the
orientation chosen in \eqref{eq:A-m3-columns}.  Write
$\Delta_t=\operatorname{diag}(\Delta_{t,L},\Delta_{t,R})$ in two
three-coordinate blocks and define
\begin{equation}\label{eq:ordinary-principal-scale}
 \kappa_t:=\det(H_t^{\rm D}\Delta_{t,R})
 =\frac{
 a_3[t-1]a_3[t]^2a_3[t+1]^4a_3[t+2]a_3[t+3]}
 {a_3[t+4]a_3[t+5]a_3[t+6]}.
\end{equation}

\begin{corollary}
\label{cor:ordinary-principal-readout}
The principal observable satisfies
\begin{equation}\label{eq:ordinary-principal-readout}
 \ell_yZ[k]=\eta\kappa_{k-4}e_{\rm pr}^{\mathsf T}.
\end{equation}
For symmetric data, $\ell_y\Pi_{\rm pr}=\ell_y$.
For skew data in the stated Hodge orientation,
$\ell_y\Pi_+=\ell_y$ and $\ell_y\Pi_-=0$.
Thus, for a row-column state $v[k]$, its principal coordinate is recovered
from the corresponding projected state by
\[
 e_{\rm pr}^{\mathsf T}v[k]
 =\eta\kappa_{k-4}^{-1}\ell_y\Pi Z[k]v[k],
 \qquad
 \Pi:=
 \begin{cases}
 \Pi_{\rm pr},&\varepsilon=1,\\
 \Pi_+,&\varepsilon=-1.
 \end{cases}
\]
\end{corollary}

\begin{proof}
Every nonprincipal column in \eqref{eq:pAB-p3} has zero
$\mathbf e_4\wedge\mathbf e_5\wedge\mathbf e_6$ coordinate.
For $B=1$ and $B=12$ a variable factor is supported in the first coordinate
half; the other proper $B$-types have a fixed factor in that half.
The level-three column includes $X_0^{(3)}[k]$, a multiple of
$\mathbf e_1$.  The principal column therefore gives
\[
 \ell_y A^{(3,3)}[k]=\eta e_{\rm pr}^{\mathsf T}.
\]
The signs in \eqref{eq:complement-map-33} give
$\ell_y\mathcal P=\ell_y$, while
\[
 T_t^{-1}
 =\operatorname{diag}(\Delta_{t,L},H_t^{\rm D}\Delta_{t,R}).
\]
Its third compound multiplies the all-right readout by
$\kappa_t$.  This proves \eqref{eq:ordinary-principal-readout}.
Multiplying the last three diagonal entries of $\Delta_t$ and using
$\det H_t^{\rm D}=r_t^2r_{t+1}$ gives the explicit expression
\eqref{eq:ordinary-principal-scale}.

In the symmetric case, every coordinate wedge in the image of
$\mathsf L$ contains a left-half factor, so $\ell_y\mathsf L=0$ and
$\ell_y\Pi_{\rm pr}=\ell_y$.  In the skew case, the all-right coordinate
is a fixed plus coordinate of the split Hodge involution.  This proves the
two Hodge readout identities and the displayed recovery formula.
\end{proof}

This comparison concerns the ordinary specialization $B=J$.  Direct
finite-Maya coordinates for two independent initial layers remain a
separate problem.  For ordinary bands, the full moving similarities are
available for $p\le3$; their extension to $p\ge4$ remains open.
Theorem~\ref{thm:flagged-moving-skew-hodge} supplies the direct ordinary
skew row-column Hodge projections in arbitrary balanced width.
The primitive bidegree used here is the grading of the standardized
symplectic exterior module.  It is independent of the exchange grading of
\eqref{eq:sigmaAB} and does not supply the parameter-independent
levelwise straightening for that encoding excluded in
Section~\ref{subsec:structural-intermediate}.

\section{Reciprocal symmetry and observable quotients}\label{sec:symquotients}

The construction in this section starts from a reciprocal or
anti-reciprocal polynomial. Shevelev's work
\cite{Shevelev1991,Shevelev1992,Shevelev1993} describes recurrence spectra
via associated matrices. The symmetry paper
\cite{AlekseyevKhomovskySymmetries2026} counts the distinct root products
for generic balanced symmetric and skew-symmetric bands. We construct
the reduced middle-compound polynomial directly from the coefficients
and realize its shift companion as an observable quotient of the full
middle exterior power. We work in characteristic zero until
Section~\ref{subsec:modular-rowcolumn}, where an integral coordinate
map gives the corresponding modular subquotient.

Let
\begin{equation}\label{eq:abstract-reciprocal}
 P(x)=x^{2m}+p_1x^{2m-1}+\cdots+p_{2m},
 \qquad
 x^{2m}P(x^{-1})=\varepsilon P(x),
 \quad \varepsilon\in\{1,-1\}.
\end{equation}
Thus $p_{2m}=\varepsilon$.

\subsection{The coefficient-level reduced polynomial}

Let the Dickson--Chebyshev polynomials be defined by
\begin{equation}\label{eq:Dickson}
 \Psi_0(y)=2,\qquad
 \Psi_1(y)=y,\qquad
 \Psi_{k+1}(y)=y\Psi_k(y)-\Psi_{k-1}(y),
\end{equation}
so that
\begin{equation}\label{eq:Dicksontrace}
 \Psi_k(x+x^{-1})=x^k+x^{-k}.
\end{equation}

Assume first $\varepsilon=1$.  There is a unique monic polynomial $Q_+(y)$
of degree $m$ such that
\begin{equation}\label{eq:pairtraceplus}
 P(x)=x^mQ_+(x+x^{-1}).
\end{equation}
Writing
\[
 P(x)=x^{2m}+p_1x^{2m-1}+\cdots+p_mx^m+\cdots+p_1x+1,
\]
one has
\begin{equation}\label{eq:pairtracepluscoeff}
 Q_+(y)=\Psi_m(y)+p_1\Psi_{m-1}(y)+\cdots
       +p_{m-1}\Psi_1(y)+p_m.
\end{equation}
Let $J_+$ be any companion matrix of $Q_+$ and put
\begin{equation}\label{eq:ABkplus}
 A_k=\det\bigl(I+\Psi_k(J_+)\bigr),\qquad
 B_k=\det\bigl(I-\Psi_k(J_+)\bigr).
\end{equation}
Set
\begin{equation}\label{eq:symreduceddegree}
 D_+=\frac{3^m+1}{2},\qquad
 r_k^+=\frac{A_k+(-1)^mB_k}{2}.
\end{equation}
Starting from $h_0^+=1$, define
\begin{equation}\label{eq:Newtonplus}
 jh_j^+=-\sum_{k=1}^j h_{j-k}^+r_k^+,
 \qquad 1\le j\le D_+,
\end{equation}
and put
\begin{equation}\label{eq:Hplus}
 H_+(t)=t^{D_+}+h_1^+t^{D_+-1}+\cdots+h_{D_+}^+.
\end{equation}

For $\varepsilon=-1$, the polynomial $P$ is divisible by $x^2-1$.  Put
$r=m-1$ and define the monic degree-$r$ polynomial $Q_-$ by
\begin{equation}\label{eq:pairtraceminus}
 \frac{P(x)}{x^2-1}=x^rQ_-(x+x^{-1}).
\end{equation}
Let $J_-$ be a companion matrix of $Q_-$ and set
\begin{equation}\label{eq:Akminus}
 A_k^-=\det\bigl(I+\Psi_k(J_-)\bigr),
\end{equation}
with the empty determinant interpreted as $1$ when $m=1$.  Put
\begin{equation}\label{eq:skewreduceddegree}
 D_0=3^{m-1}.
\end{equation}
Starting from $g_0=1$, define
\begin{equation}\label{eq:Newtonminus}
 jg_j=-\sum_{k=1}^j g_{j-k}A_{2k}^-,
 \qquad 1\le j\le D_0,
\end{equation}
and set
\begin{equation}\label{eq:Gminus}
 G_-(w)=w^{D_0}+g_1w^{D_0-1}+\cdots+g_{D_0},
 \qquad
 H_-(t)=G_-(t^2).
\end{equation}
Thus $\deg H_-=2\cdot3^{m-1}$.

Let $\mathsf A$ be the shift companion of $P$,
\begin{equation}\label{eq:shiftcompanionP}
 \mathsf A=
 \begin{bmatrix}
 0&1&0&\cdots&0\\
 0&0&1&\ddots&\vdots\\
 \vdots&&\ddots&\ddots&0\\
 0&\cdots&0&0&1\\
 -p_{2m}&-p_{2m-1}&\cdots&-p_2&-p_1
 \end{bmatrix},
\end{equation}
and put
\[
 V=\mathbb K^{2m},\qquad
 W=\bigwedge^mV,\qquad
 \mathsf T=\bigwedge^m\mathsf A.
\]

\begin{theorem}\label{thm:symmetry-polynomial}
The polynomial $H_\varepsilon$, meaning $H_+$ for $\varepsilon=1$ and
$H_-$ for $\varepsilon=-1$, satisfies
\begin{equation}\label{eq:HTzero}
 H_\varepsilon(\mathsf T)=0.
\end{equation}
On the generic locus where $P$ has simple roots and no multiplicative
coincidences among middle root products occur beyond those forced by
reciprocal pairing, $H_\varepsilon$ is the minimal polynomial of $\mathsf T$.
Its degree is
\begin{equation}\label{eq:reduceddimensions}
 D_\varepsilon=
 \begin{cases}
 (3^m+1)/2,&\varepsilon=1,\\
 2\cdot3^{m-1},&\varepsilon=-1.
 \end{cases}
\end{equation}
The construction uses matrices of order at most $m$ in the reciprocal case
and $m-1$ in the anti-reciprocal case; the full middle compound need not be
formed.
\end{theorem}

\begin{proof}
For $\varepsilon=1$, write the generic roots as reciprocal pairs
$x_1,x_1^{-1},\ldots,x_m,x_m^{-1}$.  The roots of $Q_+$ are
$z_i=x_i+x_i^{-1}$, and therefore
\begin{align}\label{eq:ABrootproducts}
 A_k&=\prod_{i=1}^m(1+x_i^k+x_i^{-k}),\notag\\
 B_k&=\prod_{i=1}^m(1-x_i^k-x_i^{-k}).
\end{align}
Let
\[
 \mathcal E_+=\left\{x_1^{\delta_1}\cdots x_m^{\delta_m}:
 \delta_i\in\{-1,0,1\},\
 \#\{i:\delta_i\ne0\}\equiv m\pmod2\right\}.
\]
The parity projector gives
\begin{equation}\label{eq:paritypowersum}
 \sum_{\eta\in\mathcal E_+}\eta^k
 =\frac12\left[
  \prod_i(1+x_i^k+x_i^{-k})
  +(-1)^m\prod_i(1-x_i^k-x_i^{-k})
 \right]
 =r_k^+.
\end{equation}
Generically the elements of $\mathcal E_+$ are distinct and their number is
$D_+$.  Newton's identities therefore give
\begin{equation}\label{eq:Hplusproduct}
 H_+(t)=\prod_{\eta\in\mathcal E_+}(t-\eta).
\end{equation}
These are exactly the distinct eigenvalues of the middle compound.

For $\varepsilon=-1$, the fixed roots are $1$ and $-1$ and the remaining
roots are $x_1,x_1^{-1},\ldots,x_{m-1},x_{m-1}^{-1}$.  The middle products
belong to
\begin{equation}\label{eq:Eminus}
 \mathcal E_-=\left\{\pm x_1^{\delta_1}\cdots x_{m-1}^{\delta_{m-1}}:
 \delta_i\in\{-1,0,1\}\right\}.
\end{equation}
The $k$th power sum of their squares, with the sign identified, is
\[
 \prod_{i=1}^{m-1}(1+x_i^{2k}+x_i^{-2k})=A_{2k}^-.
\]
Thus \eqref{eq:Newtonminus} gives
\[
 G_-(w)=\prod_{\delta\in\{-1,0,1\}^{m-1}}
 \left(w-x_1^{2\delta_1}\cdots x_{m-1}^{2\delta_{m-1}}\right),
\]
and $H_-(t)=G_-(t^2)$ vanishes on every middle eigenvalue.  On the stated
generic locus all reduced eigenvalues are distinct, so the displayed
polynomials are the minimal polynomials of $\mathsf T$.

All coefficients produced above are symmetric rational expressions in the
roots and hence coefficient expressions in $P$.  Therefore the annihilation
identity extends from the generic root locus to every specialization of
\eqref{eq:abstract-reciprocal} in characteristic zero.
\end{proof}

\subsection{The canonical observable quotient}

Write
\[
 H_\varepsilon(t)=t^{D_\varepsilon}
 +h_1t^{D_\varepsilon-1}+\cdots+h_{D_\varepsilon},
\]
and let $\mathcal C_\varepsilon$ be its shift companion,
\begin{equation}\label{eq:shiftcompanionH}
 \mathcal C_\varepsilon=
 \begin{bmatrix}
 0&1&0&\cdots&0\\
 0&0&1&\ddots&\vdots\\
 \vdots&&\ddots&\ddots&0\\
 0&\cdots&0&0&1\\
 -h_{D_\varepsilon}&-h_{D_\varepsilon-1}&\cdots&-h_2&-h_1
 \end{bmatrix}.
\end{equation}
Let
\[
 \ell=e_1^*\wedge\cdots\wedge e_m^*\in W^*
\]
be the first Pl\"ucker coordinate and define
\begin{equation}\label{eq:canonicalQ}
 \mathcal Q_\varepsilon(w)=
 \begin{bmatrix}
 \ell(w)\\
 \ell(\mathsf T w)\\
 \vdots\\
 \ell(\mathsf T^{D_\varepsilon-1}w)
 \end{bmatrix}.
\end{equation}

\begin{theorem}\label{thm:canonicalquotient}
On the generic locus of Theorem~\ref{thm:symmetry-polynomial},
\begin{equation}\label{eq:intertwiner}
 \mathcal Q_\varepsilon\mathsf T
 =\mathcal C_\varepsilon\mathcal Q_\varepsilon,
\end{equation}
and $\mathcal Q_\varepsilon$ has rank $D_\varepsilon$.  Hence
$\ker\mathcal Q_\varepsilon$ is $\mathsf T$-invariant and
\begin{equation}\label{eq:quotientiso}
 W/\ker\mathcal Q_\varepsilon\simeq\mathbb K^{D_\varepsilon},
\end{equation}
with the induced operator identified with $\mathcal C_\varepsilon$.
Moreover, if $I\in\binom{[2m]}m$ and $e_I$ is the corresponding exterior
basis vector, then for $0\le k<D_\varepsilon$,
\begin{equation}\label{eq:quotientminor}
 (\mathcal Q_\varepsilon)_{k+1,I}
 =\det\bigl((\mathsf A^k)_{[m],I}\bigr).
\end{equation}
Thus the quotient map itself is obtained from $m\times m$ minors of powers
of the fundamental companion.
\end{theorem}

\begin{proof}
The first $D_\varepsilon-1$ coordinates of
$\mathcal Q_\varepsilon(\mathsf T w)$ are shifted coordinates of
$\mathcal Q_\varepsilon(w)$, while \eqref{eq:HTzero} supplies the last row
of \eqref{eq:shiftcompanionH}.  This proves \eqref{eq:intertwiner}.

For the rank, work over an algebraic closure on the generic locus.  If
$\xi_1,\ldots,\xi_{2m}$ are the roots of $P$, the shift companion has
eigenvectors
\begin{equation}\label{eq:companionrootvector}
 v(\xi)=(1,\xi,\ldots,\xi^{2m-1})^{\mathsf T}.
\end{equation}
For $I=\{i_1<\cdots<i_m\}$, the wedge $v_I$ is a middle-compound
eigenvector with eigenvalue $\eta_I=\prod_{i\in I}\xi_i$, and
\begin{equation}\label{eq:PluckerVandermonde}
 \ell(v_I)
 =\prod_{1\le r<s\le m}(\xi_{i_s}-\xi_{i_r})\ne0.
\end{equation}
Choose one $I(\eta)$ for each distinct reduced eigenvalue.  Then
\[
 \mathcal Q_\varepsilon(v_{I(\eta)})
 =\ell(v_{I(\eta)})(1,\eta,\ldots,\eta^{D_\varepsilon-1})^{\mathsf T}.
\]
These columns form a Vandermonde matrix times a nonzero diagonal matrix, so
$\operatorname{rank}\mathcal Q_\varepsilon=D_\varepsilon$.

Finally, the $(I,J)$ entry of $\bigwedge^mM$ is the minor $\det M_{I,J}$.
Apply this to $M=\mathsf A^k$ and take the first exterior row to obtain
\eqref{eq:quotientminor}.
\end{proof}

\subsection{Composition with finite-Maya coordinates}

Assume now that the Toeplitz bandwidth is balanced, $p=m$, and that
\begin{equation}\label{eq:toeplitz-reflection}
 a_{-s}=\varepsilon a_s,
 \qquad
 \varepsilon\in\{1,-1\},
\end{equation}
with $a_0=0$ when $\varepsilon=-1$.  Then
\[
 P(x)=\frac{q(x)}{a_m}
\]
is monic and satisfies \eqref{eq:abstract-reciprocal}.  Since
$C_q=C_P$ and
\[
 T=(-1)^ma_m\bigwedge^m C_P,
\]
we have
\begin{equation}\label{eq:Ttranspose-scaled}
 T^{\mathsf T}=s\,\mathsf T,
 \qquad s=(-1)^ma_m.
\end{equation}

\begin{corollary}
\label{cor:rowcolumn-reduced}
At every genuine-band specialization where the quotient of
Theorem~\ref{thm:canonicalquotient} has full rank, put
\[
 \mathcal R_\varepsilon
 =\mathcal Q_\varepsilon K^{-\mathsf T}D.
\]
Then
\begin{equation}\label{eq:rowcolumn-reduced-intertwiner}
 \mathcal R_\varepsilon Q
 =s\,\mathcal C_\varepsilon\mathcal R_\varepsilon,
 \qquad s=(-1)^ma_m,
\end{equation}
and $\mathcal R_\varepsilon$ has rank $D_\varepsilon$.  Thus the
symmetry-reduced companion is a canonical observable quotient of the sparse
row-column transfer, reached through the explicit finite-Maya coordinates.
\end{corollary}

\begin{proof}
Lemma~\ref{lem:transpose-intertwining} and
\eqref{eq:Ttranspose-scaled} give
\[
 (K^{-\mathsf T}D)Q=s\,\mathsf T(K^{-\mathsf T}D).
\]
Apply $\mathcal Q_\varepsilon$ on the left and use
\eqref{eq:intertwiner}.  The rank statement follows because
$K^{-\mathsf T}D$ is invertible and $\mathcal Q_\varepsilon$ has rank
$D_\varepsilon$.
\end{proof}

\subsection{Primitive and Hodge reductions in boundary coordinates}
\label{subsec:structural-intermediate}

For symmetric symbols the finite-Maya similarity gives a primitive
symplectic quotient. Its bidegrees need not give the dimensions of the
spans of normalized minors at the corresponding exchange levels.
For $m=3$ the primitive bidegree $j=2$ has dimension six, as we compute
below. Yet seven
normalized minors of \eqref{eq:sigmaAB} at $j=2$ and $n=3$ are
linearly independent as polynomials in $a_0,a_1,a_2,a_3$ over the
constants. The coefficient certificate has determinant $-1$
\cite[Proposition~2.1]{AlekseyevKhomovskySymmetriesSupplement2026}.
Thus six functions cannot span this level over the constants.

To compare conventions, write $(I;J)$ for the literal row and column
deletion offsets from the bottom and right edges of $A_{n+j}$: an offset
$i$ deletes index $n+j+1-i$.  Thus \eqref{eq:sigmaAB} has literal signature
$(B;\widehat A)$.  Write $12$ for $\{1,2\}$, and similarly for other subsets.
The explicit twenty-state list of
\cite[Proposition~2.2]{AlekseyevKhomovskySymmetriesSupplement2026}
replaces $(12;34)$ by $(24;13)$ and retains the other nineteen signatures.
Its level-two determinant polynomial sequences span a six-dimensional
space.  The new state is the transpose partner of the common state
$(13;24)$, so the two dimension statements concern different coordinate
families.  Both complete state comparisons and coefficient certificates
are given in the cited propositions.  The six-dimensional span alone
does not supply a closed six-state determinant transfer or a universal
levelwise reduction for all $m$.

We now construct the primitive reduction in finite-Maya coordinates.
Assume $p=m$, $a_{-r}=a_r$, and $a_m\ne0$, and work over a field
$\mathbb K$ of characteristic zero.  Put $\gamma:=(-1)^ma_m$, define the
$m\times m$ matrix $L_{\rm s}$, and set
\begin{equation}\label{eq:primitive-standardization}
 \begin{gathered}
 (L_{\rm s})_{ij}:=
 \begin{cases}
 a_{m-i+j}/a_m,&j\le i,\\
 0,&j>i,
 \end{cases}
 \qquad S_{\rm s}:=\operatorname{diag}(I_m,L_{\rm s}^{-1}),\\
 N_{\rm s}:=S_{\rm s}^{-1}C_q^{\mathsf T}S_{\rm s},
 \qquad Z_{\rm s}:=(\bigwedge^mS_{\rm s}^{-1})K^{-\mathsf T}D.
 \end{gathered}
\end{equation}
Here $L_{\rm s}$ is unit lower triangular.  In $V=\mathbb K^{2m}$ write
$x_i:=\mathbf e_i$, $y_i:=\mathbf e_{m+i}$, and use the symplectic form
with matrix $J_{\rm sp}:=\begin{pmatrix}0&I_m\\-I_m&0\end{pmatrix}$.
Writing $\iota_\lambda$ for interior multiplication by a covector
$\lambda$, define contraction and exterior multiplication by
\[
 \Lambda:=\sum_{i=1}^m\iota_{y_i^*}\iota_{x_i^*},
 \qquad
 \mathsf L(\alpha):=\left(\sum_{i=1}^m x_i\wedge y_i\right)\wedge\alpha.
\]
The primitive module and its middle-degree projection are
\begin{equation}\label{eq:primitive-projection}
 \begin{gathered}
 P_m:=\ker\bigl(\Lambda:\bigwedge^mV\longrightarrow\bigwedge^{m-2}V\bigr),
 \\
 \Pi_{\rm pr}:=\sum_{r=0}^{\lfloor m/2\rfloor}
       \frac{(-1)^r}{r!(r+1)!}\mathsf L^r\Lambda^r.
 \end{gathered}
\end{equation}
For $m=1$, the target of contraction is zero.  Finally set
\[
 v_y:=y_1\wedge\cdots\wedge y_m,
 \qquad \ell_x:=x_1^*\wedge\cdots\wedge x_m^*,
 \qquad w:=(\bigwedge^mN_{\rm s})^m v_y,
 \qquad \ell:=\ell_x|_{P_m}.
\]
Let $e_{\varnothing}^{\mathsf T}$ select the principal row-column state,
and write $C_r:=\binom{2r}{r}/(r+1)$ for the Catalan numbers.

\begin{corollary}\label{cor:catalan-primitive}
Let $\mathcal R_m$ denote the full balanced row-column state space.
The map $\mathcal R_{\rm pr}:\mathcal R_m\to P_m$ and transfer
\[
 \mathcal R_{\rm pr}:=\Pi_{\rm pr}Z_{\rm s},
 \qquad
 \mathcal T:=\left.\gamma\bigwedge^mN_{\rm s}\right|_{P_m}
\]
satisfy
\begin{equation}\label{eq:primitive-rowcolumn-intertwiner}
 \begin{gathered}
 \mathcal R_{\rm pr}Q=\mathcal T\mathcal R_{\rm pr},
 \qquad e_{\varnothing}^{\mathsf T}=\ell\mathcal R_{\rm pr},\\
 \operatorname{rank}\mathcal R_{\rm pr}=\dim P_m
 =\binom{2m}{m}-\binom{2m}{m-2}=C_{m+1}.
 \end{gathered}
\end{equation}
In particular, $\mathcal R_m/\ker\mathcal R_{\rm pr}\simeq P_m$.
One has $w\in P_m$ and the boundary realization
\begin{equation}\label{eq:primitive-boundary-realization}
 D_n:=\det A_n=\ell\mathcal T^n w\qquad(n\ge0),\qquad D_0:=1.
\end{equation}
All these assertions hold throughout the genuine symmetric band locus,
including repeated roots of $q$.
\end{corollary}

\begin{proof}
Let $J_{L}:=\begin{pmatrix}0&L_{\rm s}\\-L_{\rm s}^{\mathsf T}&0\end{pmatrix}$.
Direct companion multiplication gives
$C_qJ_LC_q^{\mathsf T}=J_L$ and
$S_{\rm s}^{\mathsf T}J_LS_{\rm s}=J_{\rm sp}$, so $N_{\rm s}$ is
symplectic.  Lemma~\ref{lem:transpose-intertwining} gives
\[
 Z_{\rm s}Q=\gamma(\bigwedge^mN_{\rm s})Z_{\rm s}.
\]
Theorem~\ref{thm:detK} and $\det L_{\rm s}=1$ make $Z_{\rm s}$ invertible
for every $a_m\ne0$.

For $\alpha$ of exterior degree $k$, contraction gives
\[
 \Lambda\mathsf L^r\alpha
 =\mathsf L^r\Lambda\alpha+r(m-k-r+1)\mathsf L^{r-1}\alpha.
\]
On middle degree, consecutive terms in
$\Lambda\Pi_{\rm pr}$ therefore cancel.  Also
$\Pi_{\rm pr}|_{P_m}=I$ and every nonidentity summand of $\Pi_{\rm pr}$
has image in $\mathsf L(\bigwedge^{m-2}V)$.
Both $\Lambda$ and $\mathsf L$ commute with symplectic exterior powers,
so $\Pi_{\rm pr}$ is an equivariant projection onto $P_m$.
For $m\ge2$, contraction is surjective: on degree $m-2$ a right inverse is
\[
 \sum_{r=0}^{\lfloor(m-2)/2\rfloor}
 \frac{(-1)^r}{(r+1)!(r+2)!}\mathsf L^{r+1}\Lambda^r,
\]
as the same cancellation shows; the case $m=1$ is immediate.
This proves the dimension and rank
statements, and the preceding intertwiner proves the first identity in
\eqref{eq:primitive-rowcolumn-intertwiner}.

The level-zero column of $K$ in \eqref{eq:KIsigma} is
$\mathbf e_{\{1,\ldots,m\}}$, and its entry in $D$ is $1$.
Since $S_{\rm s}$ is the identity on the first coordinate block,
$\ell_x Z_{\rm s}=e_{\varnothing}^{\mathsf T}$.
Moreover $\ell_x\mathsf L=0$ on degree $m-2$, hence
$\ell_x\Pi_{\rm pr}=\ell_x$.  This proves the observable identity.

For the initial state, extend \eqref{eq:UI} to $n\ge-m$.
The matrix $R(-m)$ in \eqref{eq:UI-minor} has its first $m$ columns zero
and its last $m$ columns upper unitriangular; thus $U(-m)=v_y$.
The shift $R(n+1)=R(n)C_q$ holds for $n\ge-m$, since the leading
complete-homogeneous index in its terminal column is
$n+2m+1-a\ge1$ for $1\le a\le m$.  Consequently
\[
 U(n)=(\bigwedge^mC_q^{\mathsf T})^{n+m}v_y,
 \qquad
 Z_{\rm s}M(n)=\gamma^n(\bigwedge^mN_{\rm s})^{n+m}v_y
\]
whenever $M(n)$ is defined, using \eqref{eq:vector-maya} and
$(\bigwedge^mS_{\rm s}^{-1})v_y=v_y$.
The principal Jacobi--Trudi identity applies also at $n=0$, proving
\eqref{eq:primitive-boundary-realization}.  The initial plane is
Lagrangian and $N_{\rm s}$ is symplectic, so $w\in P_m$.
No spectral decomposition or discriminant denominator has been used.
\end{proof}

These endpoints agree with the Green-form boundary realization in
\cite[Propositions~3.1--3.2]{AlekseyevKhomovskySymmetriesSupplement2026}.
Indeed, the first $m$ rows of $(C_q^{\mathsf T})^m$ are $[0\ I_m]$;
therefore $\ell_x(\bigwedge^mN_{\rm s})^m=\ell_y$, where
$\ell_y:=y_1^*\wedge\cdots\wedge y_m^*$, and equivalently
$D_n=\ell_y(\gamma\bigwedge^mN_{\rm s})^n v_y$.
For an explicit comparison of standardizations, distinguish the matrices
in that construction by a subscript $G$.  Their definitions give
\[
 S_G=C_q^{\mathsf T},\qquad B_G=a_mL_{\rm s},\qquad
 F_G=\operatorname{diag}(B_G^{\mathsf T},I_m),\qquad
 A_G=F_GS_GF_G^{-1}.
\]
Set
\[
 G:=F_GS_{\rm s}
 =\operatorname{diag}(a_mL_{\rm s}^{\mathsf T},L_{\rm s}^{-1}).
\]
Substitution and block multiplication give
\[
 GN_{\rm s}G^{-1}=F_GC_q^{\mathsf T}F_G^{-1}=A_G,
 \qquad G^{\mathsf T}J_{\rm sp}G=a_mJ_{\rm sp}.
\]
Thus $\bigwedge^mG$ preserves $P_m$.  Since $\det L_{\rm s}=1$, it fixes
$v_y$ and $\ell_y$, identifying both the primitive transfer and its
endpoints.  The fixed rectangular primitive-basis inclusion used in that
construction is distinct from the square, parameter-dependent finite-Maya
matrix $K$ in \eqref{eq:primitive-standardization}.

The primitive grading counts the number of $x$-vectors in this fixed
symplectic basis.  With $X:=\operatorname{span}(x_1,\ldots,x_m)$ and
$Y:=\operatorname{span}(y_1,\ldots,y_m)$, put
\[
 P_{m,j}:=P_m\cap
 \bigl((\bigwedge^jX)\wedge(\bigwedge^{m-j}Y)\bigr).
\]
The displayed right inverse maps target bidegree $(j-1,m-j-1)$ to
bidegree $(j,m-j)$, so
\[
 \dim P_{m,j}
 =\binom mj^2-\binom m{j-1}\binom m{j+1}
 =\frac1{m+1}\binom{m+1}{j}\binom{m+1}{j+1}.
\]
For the encoding \eqref{eq:sigmaAB}, the obstruction above excludes a
universal interpretation of these bidegrees as dimensions of
parameter-independent exchange-level quotients.  The transfer
$\mathcal T$ need not preserve the individual pieces.
The explicit map $\mathcal R_{\rm pr}$ can mix exchange levels and can be
dense.  Any further sparse identification must establish its own domain,
rank, intertwining relation, and endpoint maps.

The symmetric observable quotient of Corollary~\ref{cor:rowcolumn-reduced}
factors through $\mathcal R_{\rm pr}$: its rows on $P_m$ are
$\ell(\gamma^{-1}\mathcal T)^k$ for $0\le k<D_+$.
Thus, on the generic observable locus, the valid whole-space dimensions are
\[
 \binom{2m}{m}\longrightarrow C_{m+1}
 \longrightarrow\frac{3^m+1}{2}.
\]
For skew-symmetric bands, the middle exterior power splits into Hodge
summands of equal dimension. Transposition of complementary minors in a
single ambient matrix does not account for the normalization in
\eqref{eq:sigmaAB}. We now compute the transported Hodge involution in
these coordinates.

Assume for the rest of this subsection the autonomous balanced skew locus
\begin{equation}\label{eq:skew-balanced-locus}
 a_{-r}=-a_r\quad(1\le r\le m),\qquad a_0=0,\qquad a_m\ne0.
\end{equation}
Let $C=C_q\in GL_{2m}$, let $R$ be reversal, and put
\[
 F=RC^{-\mathsf T}R.
\]
Set $x_r=a_r/a_m$ and define the unit lower-triangular Toeplitz matrix
\begin{equation}\label{eq:Lm-hodge}
 (L_m)_{ij}=\begin{cases}
 x_{m-i+j},&i\ge j,\\0,&i<j,
 \end{cases}
 \qquad
 T_0=\operatorname{diag}(I_m,L_m^{-1}).
\end{equation}

\begin{lemma}
\label{lem:split-orthogonal-standardization}
Let $S$ be the $m\times m$ super-shift and put
\[
 \ell=(1,x_{m-1},\ldots,x_1)^{\mathsf T},\qquad
 u=(x_{m-1},\ldots,x_1,0)^{\mathsf T}.
\]
Then
\begin{equation}\label{eq:N-hodge-standard}
 N:=T_0^{-1}FT_0
 =\begin{pmatrix}
 S&e_me_1^{\mathsf T}\\
 e_m\ell^{\mathsf T}&S-u e_1^{\mathsf T}
 \end{pmatrix}
\end{equation}
and, for
\[
 J_0=\begin{pmatrix}0&I_m\\I_m&0\end{pmatrix},
\]
\begin{equation}\label{eq:orthogonal-N}
 N^{\mathsf T}J_0N=J_0,\qquad \det N=-1.
\end{equation}
\end{lemma}

\begin{proof}
Let $r=(0,x_1,\ldots,x_{m-1})^{\mathsf T}$.  Direct calculation gives
\[
 F=\begin{pmatrix}
 S&e_me_1^{\mathsf T}\\e_m\ell^{\mathsf T}&S-e_mr^{\mathsf T}
 \end{pmatrix}.
\]
The only nontrivial gauge identity is the Toeplitz commutator
\[
 L_mS-SL_m=e_mr^{\mathsf T}-u e_1^{\mathsf T}.
\]
Since $L_me_m=e_m$ and $e_1^{\mathsf T}L_m=e_1^{\mathsf T}$, conjugating by
$T_0$ gives \eqref{eq:N-hodge-standard}.  Multiplication of the four blocks
then gives \eqref{eq:orthogonal-N}; the determinant follows from the companion
form.
\end{proof}

Write the standardized fundamental space as $V=U\oplus U^\vee$ with basis
$u_1,\ldots,u_m,v_1,\ldots,v_m$ paired by $J_0$.  For
$A,B\in\binom{[m]}j$ put
\[
 E_{A,B}=u_A\wedge v_{B^c}.
\]

\begin{lemma}\label{lem:standard-hodge}
With the standard orientation, the middle Hodge involution satisfies
\begin{equation}\label{eq:hodge-subset-transpose}
 \star E_{A,B}=(-1)^{j+\sum A+\sum B}E_{B,A}.
\end{equation}
Moreover
\begin{equation}\label{eq:hodge-anticommute-N}
 \star\,\bigl(\bigwedge^mN\bigr)
 =-\bigl(\bigwedge^mN\bigr)\star.
\end{equation}
\end{lemma}

\begin{proof}
The complement of $u_A\wedge v_{B^c}$ in the split basis is
$u_B\wedge v_{A^c}$.  Moving the complementary factors into standard order
gives the sign in \eqref{eq:hodge-subset-transpose}.  Hence $\star^2=I$.
Hodge naturality for the orthogonal map $N$ introduces its orientation
character; by Lemma~\ref{lem:split-orthogonal-standardization}, $\det N=-1$,
which gives \eqref{eq:hodge-anticommute-N}.
\end{proof}

For compatibility with the finite-Maya state convention use the harmless
global normalization
\[
 \star_0=(-1)^m\star.
\]
For odd $m$ this only exchanges the names of the two Hodge eigenspaces.

We next isolate the exceptional normalization seam.  For a level-$j$ state
write $k_{A,B}=D_{A,B}K_{\bullet,A,B}$, where $D$ is the state-sign gauge
\eqref{eq:signature-sign}.  If $1\in S$ and $r\notin S$, set
\[
 S^{(r)}=(S\setminus\{1\})\cup\{r\},\qquad
 \epsilon_S(r)=(-1)^{|\{s\in S:s>r\}|},\qquad
 c_r=(-1)^{m+r}\frac{a_{r-1}}{a_m}.
\]

\begin{lemma}\label{lem:seam-straightening}
Assume $1\in A\cap B$ and put
$A_0=A\setminus\{1\}$, $B_0=B\setminus\{1\}$.  Define
\begin{equation}\label{eq:sheared-f-column}
 f_{A,B}=k_{A,B}-
 \sum_{\substack{2\le r\le m\\r\notin A}}
 \epsilon_A(r)c_r\,k_{A^{(r)},B},
\end{equation}
and put $f_{A,B}=k_{A,B}$ away from the seam.  Then
\begin{equation}\label{eq:seam-lower-level}
 f_{A,B}=(-1)^j\bigl(\bigwedge^mC\bigr)f_{A_0,B_0}.
\end{equation}
\end{lemma}

\begin{proof}
At a seam state the normalized signature has $x_j=j$ and $y_1=j-m$.
For a compound row $I$, introduce the augmented Jacobi--Trudi column
\[
 w_{I,x}(r)=
 \begin{pmatrix}c(r)|_I\\h_{r-m-x_1}\\\vdots\\h_{r-m-x_j}\end{pmatrix}.
\]
The companion block obeys the homogeneous recurrence, while the bottom block
satisfies the inhomogeneous identity
\begin{equation}\label{eq:JT-inhomogeneous-seam}
 \sum_{q=0}^{2m}a_{q-m}h_{r+q-m-x}
 =a_m\,\delta_{r,x-m}.
\end{equation}
Thus
\[
 \sum_{q=0}^{2m}a_{q-m}w_{I,x}(r+q)
 =a_m\sum_{t=1}^j\delta_{r,x_t-m}e_{m+t}.
\]
Set $r=j-m$.  Since $x_j=j$, only the final bottom row contributes.  Solving
for the exceptional first column, using $a_{-m}=-a_m$, and discarding terms
that duplicate fixed tail or existing $y$-columns gives
\begin{equation}\label{eq:raw-seam-straightening}
 K_{\bullet,A,B}=-S_{A,B}
 -\sum_{\substack{2\le r\le m\\r\notin A}}
 \epsilon_A(r)\frac{a_{r-1}}{a_m}K_{\bullet,A^{(r)},B},
\end{equation}
where $S_{A,B}$ is the determinant with the exceptional first column replaced
by the source vector $e_{m+j}$.

Deleting that source row and column leaves exactly the level-$(j-1)$ data for
$(A_0,B_0)$, shifted by $+1$.  The Jacobi--Trudi differences are unchanged and
$c(r+1)=Cc(r)$, so Cauchy--Binet gives
\[
 S_{A,B}=(-1)^{m+j+1}(\bigwedge^mC)K_{\bullet,A_0,B_0}.
\]
Finally
\[
 \frac{D_{A,B}}{D_{A^{(r)},B}}=(-1)^{m+1-r}
\]
converts \eqref{eq:raw-seam-straightening} into
\eqref{eq:sheared-f-column}--\eqref{eq:seam-lower-level}.
\end{proof}

Let $P$ denote the fixed reversal/complement identification from the direct
middle compound to the reversed-dual middle compound and define the
standardized finite-Maya map
\[
 Z=(\bigwedge^mT_0^{-1})PA.
\]
The pullback Hodge involution is
\begin{equation}\label{eq:J-hodge-pullback}
 J=Z^{-1}\star_0 Z.
\end{equation}

\begin{theorem}
\label{thm:explicit-skew-hodge}
On the balanced autonomous skew locus \eqref{eq:skew-balanced-locus}, the
operator \eqref{eq:J-hodge-pullback} has the following local row-column
formula.  For a coordinate vector $v=(v_{A,B})$,
\begin{equation}\label{eq:J-off-seam}
 (Jv)_{A,B}=v_{B,A}
 \qquad\text{if }1\notin A\text{ or }1\notin B,
\end{equation}
whereas for $1\in A\cap B$,
\begin{equation}\label{eq:J-on-seam}
 \begin{aligned}
 (Jv)_{A,B}={}&-v_{B,A}\\
 &+\sum_{\substack{2\le r\le m\\r\notin A}}
   \epsilon_A(r)c_r\,v_{B,A^{(r)}}\\
 &+\sum_{\substack{2\le r\le m\\r\notin B}}
   \epsilon_B(r)c_r\,v_{B^{(r)},A}.
 \end{aligned}
\end{equation}
In particular
\begin{equation}\label{eq:J-involution-anticommute}
 J^2=I,\qquad JQ=-QJ.
\end{equation}
Therefore
\[
 \mathcal R_\pm=\ker(J\mp I)
\]
are explicit transported Hodge halves of dimension
$\frac12\binom{2m}{m}$; one step exchanges them and $Q^2$ preserves each.
Generically
\begin{equation}\label{eq:J-nnz}
 \operatorname{nnz}(J)=\binom{2m}{m}
 +(m-1)\binom{2m-2}{m-1},
\end{equation}
and every row has at most $2m-1$ nonzero entries.
\end{theorem}

\begin{proof}
Away from $1\in A\cap B$, normalized transposition is literal, so
\eqref{eq:hodge-subset-transpose} gives \eqref{eq:J-off-seam} after the state
sign gauge.  At the seam, Lemma~\ref{lem:seam-straightening} produces the
one-sided triangular shear $k\mapsto f$.  On the dual compound coefficient
space, \eqref{eq:hodge-anticommute-N} becomes
\[
 \star_0^\vee(\bigwedge^mC)
 =-(\bigwedge^mC)\star_0^\vee.
\]
Using \eqref{eq:seam-lower-level} and the off-seam transpose action at level
$j-1$ gives
\[
 \star_0^\vee f_{A,B}=-f_{B,A}
 \qquad(1\in A\cap B),
\]
while off the seam $\star_0^\vee f_{A,B}=f_{B,A}$.  Undoing the shear on the
primal row-column coordinates gives exactly \eqref{eq:J-on-seam}.  Thus
$ZJ=\star_0Z$, proving that the displayed $J$ is the actual Hodge pullback.

At fixed level split the $j$-subsets according as $1$ is absent/present.  If
$R_j$ is the replacement matrix
$(R_j)_{A,A^{(r)}}=\epsilon_A(r)c_r$, then \eqref{eq:J-off-seam}--
\eqref{eq:J-on-seam} are equivalent to
\[
 J_j\!\begin{pmatrix}X_{00}&X_{01}\\X_{10}&X_{11}\end{pmatrix}
 =\begin{pmatrix}
 X_{00}^{\mathsf T}&X_{10}^{\mathsf T}\\
 X_{01}^{\mathsf T}&-X_{11}^{\mathsf T}
 +R_jX_{10}^{\mathsf T}+X_{01}^{\mathsf T}R_j^{\mathsf T}
 \end{pmatrix}.
\]
Block multiplication gives $J_j^2=I$.  Since one-step skew compound evolution
reverses Hodge sign, transport through $Z$ gives $JQ=-QJ$.
The level trace is
\[
 \operatorname{tr}J_j=\binom{m-1}{j}-\binom{m-1}{j-1},
\]
whose sum is zero, giving equal half dimensions.  Counting the transpose
entries and the two seam-replacement families gives \eqref{eq:J-nnz}; the
row bound is immediate from \eqref{eq:J-on-seam}.
\end{proof}

\begin{remark}
The half-binomial dimension agrees numerically with the fixed-ambient
complementary-minor transpose count, but the normalized row-column levels use
different ambient section sizes.  Theorem~\ref{thm:explicit-skew-hodge}
does not define a levelwise quotient: it gives a sparse global involution on
the full row-column space whose eigenspaces are transported Hodge summands.
This is exactly why the seam correction terms in \eqref{eq:J-on-seam} are
necessary.
\end{remark}

The skew two-step structural dimensions may therefore be summarized as
\[
 \binom{2m}{m}\longrightarrow\frac12\binom{2m}{m}
 \longrightarrow3^{m-1},
\]
where the first arrow means restriction to either explicit Hodge eigenspace
$\ker(J\mp I)$ and the last number is the generic two-step observable-mode
count of \cite{AlekseyevKhomovskySymmetries2026}. The generic one-step
order is
$2\cdot3^{m-1}$.

The following Hankel criterion tests whether the initial vector of the
observable quotient is cyclic.

\begin{lemma}\label{lem:hankel-krylov}
Let $\mathcal C$ be a $D\times D$ shift companion matrix and let
$y_0\in\mathbb K^D$.  If
\[
 u_n=e_1^{\mathsf T}\mathcal C^n y_0,
\]
then
\begin{equation}\label{eq:hankel-krylov}
 \det\bigl(u_{i+j}\bigr)_{0\le i,j<D}
 =\det\bigl[y_0\ \ \mathcal Cy_0\ \ \cdots\ \
              \mathcal C^{D-1}y_0\bigr].
\end{equation}
Consequently the Hankel determinant is nonzero if and only if $y_0$ is a
cyclic vector for $\mathcal C$.  In that case the minimal homogeneous
constant-coefficient recurrence for $(u_n)$ has degree $D$.
\end{lemma}

\begin{proof}
For the shift-companion convention,
$e_1^{\mathsf T}\mathcal C^i=e_{i+1}^{\mathsf T}$ for $0\le i<D$.
Thus
\[
 u_{i+j}=e_{i+1}^{\mathsf T}\mathcal C^j y_0,
\]
so the Hankel matrix is exactly the Krylov matrix on the right side of
\eqref{eq:hankel-krylov}.  Its determinant is nonzero precisely when the
first $D$ Krylov vectors span.  The companion polynomial gives an
annihilator of degree $D$, while nonzero Hankel determinant rules out every
smaller degree.
\end{proof}

\begin{remark}\label{rem:quotient-applications}
We apply this quotient to the independent layers of the Dodgson
structural paper \cite{AlekseyevKhomovskyDodgson2026}. Work in
characteristic zero on a generic regular chart of the compatible
balanced Toeplitz data.  Write $a_s$ for
the first-layer coefficients and $b_s$ for the denominator-layer
coefficients, and assume
\[
 a_{-s}=\varepsilon a_s,\qquad b_{-s}=b_s,\qquad
 \varepsilon\in\{1,-1\},\qquad a_mb_m\ne0,
\]
with $a_0=0$ in the skew case.  Its shifted Dodgson values $X_{j,n}$,
$0\le j\le2m$, have initial values
$X_{j,0}:=b_{j-m}$ and $X_{j,1}:=a_{j-m}$; the principal sequence is
$X_{m,n}$.  The independently constructed Q-system satisfies
\[
 X_{j,n+1}X_{j,n-1}=X_{j,n}^2-X_{j-1,n}X_{j+1,n}
 \qquad(1\le j<2m,\ n\ge1),
\]
with geometric boundary layers.  Put
\begin{equation}\label{eq:dodgson-maya-normalization}
 L:=b_m,\qquad \lambda:=\frac{a_{-m}}{b_m},\qquad
 f_n:=L^{-1}\lambda^{-n}X_{1,n},\qquad
 u_n:=L^{-1}\lambda^{-n}X_{m,n}.
\end{equation}
The boundary layers are $X_{0,n}=L\lambda^n$ and
$X_{2m,n}=L(\varepsilon\lambda)^n$.
The Q-system Casoratian and reflection arguments give a monic
degree-$2m$ fundamental polynomial $P$ for $f_n$ satisfying
\eqref{eq:abstract-reciprocal}, and
\begin{equation}\label{eq:dodgson-maya-casoratian}
 u_n=\sigma_m
 \det\bigl(f_{n+r+s-m-1}\bigr)_{1\le r,s\le m},
 \qquad \sigma_m:=(-1)^{m(m-1)/2}
\end{equation}
\cite[Lemma~4.1 and Theorems~4.2, 4.5]{AlekseyevKhomovskyDodgson2026}.
In this normalization the auxiliary algebraic Q-system gauge factors
cancel; the sign in \eqref{eq:dodgson-maya-casoratian} is retained from
the minus-sign Q-system normalization of its Hankel determinant.

Let $\mathsf A$ be the shift companion of this $P$, and retain
$\mathsf T:=\bigwedge^m\mathsf A$ and the first Pl\"ucker observable
$\ell$ from Theorem~\ref{thm:canonicalquotient}.
Since the constant term of $P$ is $\varepsilon$, extend $f_n$ uniquely
to negative indices by its recurrence and set
\[
 s_t:=(f_t,\ldots,f_{t+2m-1})^{\mathsf T},\qquad
 w_0:=\sigma_m\,s_{1-m}\wedge s_{2-m}\wedge\cdots\wedge s_0.
\]
Then $s_{t+1}=\mathsf A s_t$.  Taking the first $m$ rows of the
shifted-state columns in \eqref{eq:dodgson-maya-casoratian} identifies the
first Pl\"ucker coordinate as $u_n=\ell(\mathsf T^nw_0)$.
Applying Theorems~\ref{thm:symmetry-polynomial} and
\ref{thm:canonicalquotient} here, with $D:=D_\varepsilon$, gives
\begin{equation}\label{eq:dodgson-maya-reduced-state}
 \begin{gathered}
 y_0:=\mathcal Q_\varepsilon w_0
       =(u_0,\ldots,u_{D-1})^{\mathsf T},\qquad
 u_n=e_1^{\mathsf T}\mathcal C_\varepsilon^n y_0,\\
 X_{m,n}=L\,e_1^{\mathsf T}(\lambda\mathcal C_\varepsilon)^n y_0,\\
 \lambda^D H_\varepsilon(\lambda^{-1}S)X_m=0,
 \quad (SX_m)_n:=X_{m,n+1}.
 \end{gathered}
\end{equation}
This applies the coefficient-level construction to the fundamental
Q-system operator; it does not require an identification of independent
two-layer states with the ordinary row-column basis.  The scalar identity,
after its normalization denominators are cleared, extends wherever the
prescribed reflection-compatible continuation is defined.  The displayed
state coordinates are read on a chart where their coefficients are defined.

The cyclicity condition is equally explicit.  Define
\[
 \mathcal H_\varepsilon(a,b):=
       \det\bigl(X_{m,i+j}\bigr)_{0\le i,j<D}.
\]
Factoring the geometric normalization from each row and column gives
\begin{equation}\label{eq:dodgson-maya-hankel}
 \begin{aligned}
 \det\bigl(u_{i+j}\bigr)_{0\le i,j<D}
 &=L^{-D}\lambda^{-D(D-1)}\mathcal H_\varepsilon(a,b)\\
 &=\det\bigl[y_0\ \mathcal C_\varepsilon y_0\ \cdots\
              \mathcal C_\varepsilon^{D-1}y_0\bigr].
 \end{aligned}
\end{equation}
The second equality is Lemma~\ref{lem:hankel-krylov}.
The scalar sharpness argument in
\cite[Theorem~4.7]{AlekseyevKhomovskyDodgson2026} proves independently
that $\mathcal H_\varepsilon$ is not identically zero: its all-ones
denominator specialization is the nonzero ordinary Toeplitz Hankel
certificate from the companion symmetry paper
\cite{AlekseyevKhomovskySymmetries2026}.
Consequently $y_0$ is generically cyclic, and the minimal scalar order
is $D_\varepsilon$. Equation~\eqref{eq:dodgson-maya-hankel} thus gives
a coordinate interpretation of two-layer sharpness. On the stated
chart, failure of cyclicity is exactly the
vanishing of \eqref{eq:dodgson-maya-hankel}.  Colliding roots may instead
produce confluent terms $n^rW^n$ while retaining full Hankel rank.

There is also a boundary-measurement interpretation.  The compact
Q-system network provides a $2m$-dimensional realization of the
fundamental recurrence
\cite[Sections~4.4 and~6]{DiFrancescoKedem2010SIGMA}.
After transporting the initial and terminal maps to that realization,
the minors in \eqref{eq:quotientminor} become signed partition functions
of nonintersecting paths through repeated transfer gadgets.
This explains the quotient coordinates as boundary measurements; a
literal folded graph with only $D_\varepsilon$ states remains to be
constructed.
\end{remark}

\subsection{A modular subquotient in symmetric row-column coordinates}
\label{subsec:modular-rowcolumn}

We now work in odd characteristic.  The integral matrices below agree
with $L_{\rm s},S_{\rm s},N_{\rm s},Z_{\rm s}$ in
\eqref{eq:primitive-standardization}.  Here we use the specified integral
Weyl span and its specialized pairing, without the characteristic-zero
projection $\Pi_{\rm pr}$ or a normalized levelwise straightening.
The symmetric modular reduction of
the companion structural paper
\cite[Propositions~6.1--6.2 and Theorems~6.3--6.4]
{AlekseyevKhomovskyDodgson2026} acts on a specified integral span of
Lagrangian Pl\"ucker vectors.  The finite-Maya map transports that span and
its modular pairing radical to the row-column coordinates.  We first fix
the integral map, so that specialization does not require distinct roots.

Assume $p=m$ and $a_{-j}=a_j$, and put
\[
 \mathcal R_{\rm sym}:=
 \mathbb Z[a_0,\ldots,a_m,a_m^{-1}],\qquad
 \gamma:=(-1)^m a_m.
\]
Define the unit lower-triangular matrix
\[
 L_{ij}:=
 \begin{cases}
 a_{m-i+j}/a_m,&1\le j\le i\le m,\\
 0,&i<j,
 \end{cases}
 \qquad
 S:=\operatorname{diag}(I_m,L^{-1}),\qquad
 J_{\rm sp}:=\begin{pmatrix}0&I_m\\-I_m&0\end{pmatrix}.
\]
Retain $B=K^{-\mathsf T}D$ from Lemma~\ref{lem:transpose-intertwining},
and set
\begin{equation}\label{eq:modular-standardization}
 N:=S^{-1}C_q^{\mathsf T}S,
 \qquad Z:=(\bigwedge^m S^{-1})B.
\end{equation}

\begin{lemma}\label{lem:modular-integral-map}
Over $\mathcal R_{\rm sym}$, the matrices $B$ and $Z$ are invertible and
\begin{equation}\label{eq:modular-intertwining}
 N^{\mathsf T}J_{\rm sp}N=J_{\rm sp},\qquad
 \det N=1,\qquad
 ZQ=\gamma\bigl(\bigwedge^mN\bigr)Z.
\end{equation}
\end{lemma}

\begin{proof}
With
\[
 J_L:=\begin{pmatrix}0&L\\-L^{\mathsf T}&0\end{pmatrix},
\]
direct multiplication by the forward companion gives
$C_qJ_LC_q^{\mathsf T}=J_L$: the terminal row and column equalities
are exactly $a_{-j}=a_j$.  Also $S^{\mathsf T}J_LS=J_{\rm sp}$.
Conjugating the first identity gives the first assertion in
\eqref{eq:modular-intertwining}; $\det C_q=1$ gives the second.
This is the autonomous symmetric specialization of the triangular
concomitant in the companion structural paper.

Here $e_{2m}=a_{-m}/a_m=1$.  The entries of $K$ are integral expressions in
the normalized coefficients, and Theorem~\ref{thm:detK} gives $\det K=\pm1$.
Thus $B$ is invertible over $\mathcal R_{\rm sym}$; since $\det L=1$, the
same is true of $Z$.  Finally, $BQ=\gamma(\bigwedge^m C_q^{\mathsf T})B$
gives the last identity by conjugation.  Both sides lie in the torsion-free
ring $\mathcal R_{\rm sym}$, so the
coefficient-field identities hold there and specialize to any field with
$a_m\ne0$.
\end{proof}

Write $x_i:=\mathbf e_i$, $y_i:=\mathbf e_{m+i}$, and
$\Omega_i:=x_i\wedge y_i$ for $1\le i\le m$.
A two-colored Motzkin path of length $m$ starts and ends at height zero,
stays at nonnegative height, and has steps $U,D,H_x,H_y$.
Match each up-step with its usual down-step.  Associate to the path
$\eta$ the vector $\Phi_\eta$ obtained by wedging $x_i$ or $y_i$ at
each corresponding horizontal step, in increasing order of $i$, and
wedging $\Omega_a-\Omega_b$ for every matched pair $(a,b)$.
The resulting vector has exterior degree $m$.  Put
\[
 W_{m,\mathbb Z}:=\sum_\eta\mathbb Z\Phi_\eta
 \subseteq\bigwedge^m\mathbb Z^{2m}.
\]
Within each fixed horizontal block, use interleaved exterior coordinates
and order the vertical occupancy words lexicographically, with $\Omega$
preceding the empty position.  Choosing $\Omega_a$ at every up-step gives
a distinct leading word with coefficient $1$; all other words are later.
Restricting to these leading coordinates yields a unitriangular matrix.
Interleaved coordinates differ from our standard exterior basis by an
integral signed permutation.  Consequently the $\Phi_\eta$ form an integral
basis of a saturated direct summand, of rank $C_{m+1}$.
Over a field $k$ of characteristic $\wp>2$, their span
\[
 W_m:=W_{m,\mathbb Z}\otimes_{\mathbb Z}k
\]
is stable under $\operatorname{Sp}_{2m}(k)$, is the fundamental Weyl
module $\Delta(\omega_m)$, and contains every Lagrangian Pl\"ucker vector
\cite[Proposition~6.1]{AlekseyevKhomovskyDodgson2026}; see also
\cite{Foulle2005}.

The principal state and observable have particularly simple images under
$Z$.  Let $e_{\varnothing}^{\mathsf T}$ select the level-zero row-column
coordinate, and define
\[
 v_y:=y_1\wedge\cdots\wedge y_m,
 \qquad \ell_x:=x_1^*\wedge\cdots\wedge x_m^*.
\]
\begin{lemma}\label{lem:modular-principal-state}
One has
\begin{equation}\label{eq:modular-principal-observable}
 e_{\varnothing}^{\mathsf T}Z^{-1}=\ell_x.
\end{equation}
For $n\ge0$, put
\begin{equation}\label{eq:modular-principal-orbit}
 w_n:=\gamma^n\bigl(\bigwedge^mN\bigr)^{n+m}v_y.
\end{equation}
Then $w_n\in W_m$ and $\det A_n=\ell_x(w_n)$, with $\det A_0:=1$.
Moreover $ZM(n)=w_n$ whenever the row-column state $M(n)$ is defined.
\end{lemma}

\begin{proof}
For the principal state, $j=0$ in \eqref{eq:KIsigma}, so its column of $K$
is $\mathbf e_{\{1,\ldots,m\}}$.  The corresponding entry of $D$ is $1$.
Since $B^{-1}=DK^{\mathsf T}$ and the first coordinate block of $S$ is
$I_m$, this proves \eqref{eq:modular-principal-observable}.

Extend \eqref{eq:UI} to $n\ge-m$ using $h_r=0$ for $r<0$.
At $n=-m$, the first $m$ columns of $R(n)$ in \eqref{eq:UI-minor} vanish
and its last $m$ columns form an upper-unitriangular matrix.  Hence
$U(-m)=v_y$.  The shift $R(n+1)=R(n)C_q$ holds already for $n\ge-m$:
in its terminal column the leading complete-homogeneous index is
$n+2m+1-a\ge1$ for $1\le a\le m$, so the companion recurrence applies.
Taking maximal minors gives
\[
 U(n)=\bigl(\bigwedge^m C_q^{\mathsf T}\bigr)^{n+m}v_y.
\]
Now $(\bigwedge^mS^{-1})v_y=v_y$ because $\det L=1$.
Equation~\eqref{eq:vector-maya} gives $BM(n)=\gamma^nU(n)$, proving the
state identity.  The principal Jacobi--Trudi formula gives
$\det A_n=\gamma^nU_{\{1,\ldots,m\}}(n)$ also for $n=0$, proving the
observable identity.  Finally, $N$ is symplectic and $v_y$ represents a
Lagrangian plane, so every $w_n$ belongs to $W_m$.
\end{proof}

On $W_m$ let $\langle\alpha,\beta\rangle$ be the coefficient of
$x_1y_1\cdots x_my_m$ in $\alpha\wedge\beta$, and define
\[
 R_{m,\wp}:=\operatorname{rad}
       \bigl(\langle\ ,\ \rangle|_{W_m}\bigr).
\]
This radical is formed after specialization to characteristic $\wp$.
For $s\ge0$, let $b_s(\wp)$ count Dyck paths of semilength $s$ whose
height is at most $\wp-2$, with $b_0(\wp):=1$, and put
\begin{equation}\label{eq:modular-dimension}
 D_{\wp}(m):=\sum_{s=0}^{\lfloor m/2\rfloor}
       \binom m{2s}2^{m-2s}b_s(\wp).
\end{equation}

\begin{theorem}\label{thm:modular-rowcolumn}
Over a field of characteristic $\wp>2$, define
\[
 \mathcal W_m^{\rm rc}:=Z^{-1}W_m,
 \qquad \mathcal N_{m,\wp}^{\rm rc}:=Z^{-1}R_{m,\wp}.
\]
Both spaces are $Q$-invariant, and the principal observable descends to the
subquotient
\begin{equation}\label{eq:modular-rowcolumn-subquotient}
 \mathcal W_m^{\rm rc}/\mathcal N_{m,\wp}^{\rm rc},
 \qquad
 \dim\bigl(\mathcal W_m^{\rm rc}/\mathcal N_{m,\wp}^{\rm rc}\bigr)
 =D_{\wp}(m).
\end{equation}
The classes of $Z^{-1}\Phi_\eta$ with
$\operatorname{ht}(\eta)\le\wp-2$ form a basis.
The principal determinant sequence is a matrix coefficient of the induced
constant transfer and has an annihilator of order at most $D_{\wp}(m)$.
These conclusions hold throughout $a_m\ne0$, including repeated roots of
$q$.
\end{theorem}

\begin{proof}
The symplectic map $N$ preserves $W_m$ and its exterior pairing, hence
also its radical.  Equation~\eqref{eq:modular-intertwining} transfers
these invariant spaces to the row-column side.  Up to a fixed sign,
$\ell_x$ is pairing with $v_y\in W_m$, so it annihilates $R_{m,\wp}$.
Lemma~\ref{lem:modular-principal-state} identifies the required principal
state and observable.

The radical calculation and bounded-height basis are
\cite[Proposition~6.2 and Theorem~6.3]{AlekseyevKhomovskyDodgson2026},
using Xie's local Steinberg relations \cite[Section~4]{Xie2026}.  Their block count is
\eqref{eq:modular-dimension}: choose the $2s$ vertical positions, color the
remaining horizontal steps, and choose a bounded-height Dyck path.
Transporting the basis by $Z^{-1}$ proves
\eqref{eq:modular-rowcolumn-subquotient}.  Cayley--Hamilton applied to its
induced transfer gives the scalar annihilator.  The coordinate map divides
only by $a_m$, and the modular basis is fixed independently of the symbol;
no root-separation condition is used.
\end{proof}

The local relations can likewise be written directly in row-column
coordinates.  Fix horizontal positions $H$ and colors $\chi$, let
$h_{H,\chi}$ be their singleton wedge, choose
$J\subseteq[m]\setminus H$ with $|J|=2\wp-2$, and let $\mathcal M$ be a
perfect matching of the remaining positions, writing each pair as
$\{a,b\}$ with $a<b$.  The transported radical
$\mathcal N_{m,\wp}^{\rm rc}$ is spanned by the vectors
\begin{equation}\label{eq:modular-transported-relations}
 Z^{-1}\left[
 h_{H,\chi}\left(\sum_{j\in J}\Omega_j\right)^{\wp-1}
 \prod_{\{a,b\}\in\mathcal M}(\Omega_a-\Omega_b)
 \right],
\end{equation}
where products denote wedge products.  These are relations in
characteristic $\wp$; the radical of the characteristic-zero pairing is
not the lattice to reduce.

For $\wp=3$ and $m=4$, the only radical line is generated by
\[
 (\Omega_1+\cdots+\Omega_4)^2
 =2(\Phi_{UUDD}-\Phi_{UDUD}),
\]
so the two displayed paths have equal classes and the dimension decreases
from $42$ to $41$.  The full contraction kernel behaves differently.
For $\wp=3$ and $m=6$, write
$\Omega_A:=\bigwedge_{i\in A}\Omega_i$ and set
\[
 v:=\sum_{\substack{A\subseteq[5]\\|A|=3}}\Omega_A.
\]
Symplectic contraction removes one factor and sums, so
\[
 \mathsf c(v)=3\sum_{\substack{B\subseteq[5]\\|B|=2}}\Omega_B=0.
\]
Nevertheless $v\notin W_6$.  In the block with no horizontal positions,
every Motzkin vector is a product of three differences
$\Omega_a-\Omega_b$ and has total coordinate-coefficient sum zero,
whereas $v$ has sum $\binom53=10=1$ in characteristic three.  The other
horizontal blocks have disjoint coordinate supports.  Thus the transported
Weyl span in Theorem~\ref{thm:modular-rowcolumn} cannot be replaced by the
whole contraction kernel.  No characteristic-zero primitive projection is
needed.  For a constant Toeplitz symbol, the minimal scalar order remains a
separate observability question from this modular state dimension.

\section{Partitions in a rectangle and further questions}\label{sec:partitions}

Both index sets of $K$ admit partition labels. For its rows, a subset
$I=\{i_1<\cdots<i_p\}$ of $[m+p]$ corresponds to the partition
$\lambda$ inside the $p\times m$ rectangle given by
\[
 \lambda_r:=i_{p+1-r}-(p+1-r),\qquad 1\le r\le p.
\]
Reversing both index orders in \eqref{eq:UI} and transposing gives
\[
 U_I(n)=\det[h_{n+\lambda_r-r+s}]_{r,s=1}^p
       =s_{\lambda+(n^p)}\qquad(n\ge0).
\]
Here $s_\nu$ denotes the Schur polynomial of shape $\nu$ in the roots
of $q$. Thus $n$ adds the same rectangle to each of the fixed row labels.

For the columns, use the pair $(A,B)$ of \eqref{eq:sigmaAB}.
A partition of Durfee rank
$j$ has Frobenius coordinates
\[
 (\alpha_1,\ldots,\alpha_j\mid\beta_1,\ldots,\beta_j),
\]
where
$m-1\ge\alpha_1>\cdots>\alpha_j\ge0$ and
$p-1\ge\beta_1>\cdots>\beta_j\ge0$.  Thus the arm lengths plus one form a
$j$-subset of $[m]$ and the leg lengths plus one form a $j$-subset of
$[p]$.  Conversely, such a pair of subsets determines the Frobenius
coordinates and hence the partition.  Therefore
\begin{equation}\label{eq:durfee-count}
 \#\{\lambda\subseteq p\times m:
       \operatorname{Durfee}(\lambda)=j\}
 =\binom mj\binom pj.
\end{equation}
Thus the exchange level is the Durfee rank of the column label.
This parametrization is independent of the terminal pivot bijection
in Theorem~\ref{thm:terminal-invertibility}, which assigns a row to
each column.

\paragraph{Individual coordinates.}
The bordered determinant \eqref{eq:KIsigma} involves both companion
columns and Jacobi--Trudi rows. By Lemma~\ref{lem:controlled-pole},
$e_{d_0}^{q_*(\sigma)}K_{I,\sigma}$ is a polynomial in the elementary
symmetric functions of the roots of $q$. The factor matters. For the
example following Theorem~\ref{thm:detK}, dual Jacobi--Trudi gives
\[
 e_4^2 K_{\{1,2\},\Sigma(\{1\},\{1\})}
 =e_3^2-e_2e_4
 =\det\begin{pmatrix}e_3&e_4\\e_2&e_3\end{pmatrix}
 =s_{(2,2,2)}.
\]
Can one describe the individual entries uniformly, up to sign and a
power of $e_{d_0}$, by skew Schur or flagged Jacobi--Trudi formulas
indexed directly by $I$ and $(A,B)$? Such a description would extend the
symmetric-function treatment of Toeplitz minors
\cite{Alexandersson2012,MaximenkoMoctezuma2017,GarciaGarciaTierz2020}
to the change of coordinates itself. A related question asks for a
representation-theoretic interpretation of the weighted permutation
in Theorem~\ref{thm:terminal-invertibility}.

\paragraph{Functions of the shift.}
Let $\mu\subseteq\lambda$ be partitions with at most $b$ parts, padded
with zeros, and put $d:=|\lambda|-|\mu|$. Write $f^{\lambda/\mu}$ for
the number of standard tableaux of shape $\lambda/\mu$. With $1/r!$
interpreted as zero for $r<0$, Aitken's formula
\cite{Stanley2011SkewTableaux} reads
\[
 \frac{f^{\lambda/\mu}}{d!}
 =\det\left[\frac{1}{(\lambda_i-\mu_j-i+j)!}\right]_{i,j=1}^b.
\]
Indeed, for the unilateral shift $S\mathbf e_s:=\mathbf e_{s+1}$ on
indices $s\ge0$, the matrix of $e^S$ has entries $1/(r-s)!$.
Set $v_\lambda:=\mathbf e_{\lambda_1+b-1}\wedge\cdots\wedge
\mathbf e_{\lambda_b}$ and define $v_\mu$ similarly. The determinant
is the coefficient of $v_\lambda$ in $(\bigwedge^b e^S)v_\mu$.
The sum of the occupied indices increases by $d$, so the two Maya
states can lie in different energy sectors. This suggests studying
minors of more general functions of the shift. The exponential already
has infinitely many diagonals and lies outside our finite-band theory.

\paragraph{Moving bands and symmetry.}
Two moving coordinate problems remain open. The first is to extend the
full similarity of Theorems~\ref{thm:nonautonomous-p2}
and~\ref{thm:nonautonomous-p3} to $p\ge4$. The second is to construct a
moving symplectic reduction for symmetric bands in general, extending
the ordinary $(3,3)$ case in Section~\ref{sec:ordinary-reflection-bridge}.
The skew case illustrates how the two problems can be separated.
Theorem~\ref{thm:flagged-moving-skew-hodge} already gives moving Hodge
spaces for ordinary skew bands in arbitrary semibandwidth. Its autonomous
specialization, Theorem~\ref{thm:explicit-skew-hodge}, suggests a further
question. Is there a representation-theoretic description of the one-sided
shear at the seam that is independent of the row-column algorithm?

Even for a constant symmetric band, a sparse implementation of
Corollary~\ref{cor:catalan-primitive} must specify its domain, rank,
one-step intertwining identity, and both endpoint maps. For the encoding
\eqref{eq:sigmaAB}, the seven-minor obstruction rules out a constant
straightening into the prescribed Narayana dimensions at each exchange
level. A different normalization requires its own comparison.

\paragraph{Independent condensation layers.}
Can one construct intrinsic boundary coordinates for two independent
Dodgson layers? When vaporisation produces an ordinary fixed-corner
ancestor \cite{AlekseyevKhomovskyVaporisation2026} with nonzero outer
diagonals, Corollary~\ref{cor:fixed-corner-boundary} supplies scalar
boundary maps even at a singular leading block. Poles may still occur in
the rational construction of the ancestor itself. Moreover, the second
layer need not come from exposed columns of one skew band matrix, so
the flagged one-layer proof cannot be applied directly.

\section{Conclusion}

The finite-Maya expansion separates the choice of boundary coordinates
from the order of the scalar recurrence. For an autonomous genuine band,
$K$ is invertible even when the principal determinant detects only a
proper part of the transfer space. The determinant of $K$ depends only on the
two outer diagonals. This also permits fixed corners to be handled by
changing the boundary vectors while keeping the bulk transfer fixed.

Reflection brings out two different features of these coordinates.
In the symmetric case the primitive realization has dimension $C_{m+1}$,
but its grading does not in general agree with the exchange levels.
In odd characteristic the Weyl span and its pairing radical give an
annihilator bound for the principal sequence. Minimality for a fixed
transfer is a separate question. In the skew case the Hodge involution
acts directly on the normalized minors. Its moving version satisfies
\[
 \mathsf J_{k+1}\mathsf Q^{\rm rc}[k]=-
 \mathsf Q^{\rm rc}[k]\mathsf J_k.
\]
The augmented-minor proof thus gives the exchanged Hodge spaces in
arbitrary balanced semibandwidth without first constructing a full
moving similarity.

\section*{Acknowledgements}
ChatGPT (OpenAI) assisted with literature searches, computational checks,
and editing of the manuscript.

\begingroup
\small
\sloppy

\endgroup

\end{document}